\documentclass[reqno,11pt]{amsart}
\usepackage{amsfonts,amsmath,amssymb,amsthm}
\usepackage[margin=2.75cm,heightrounded]{geometry}
\usepackage{nccmath}
\usepackage{cite}
\usepackage[dvipsnames]{xcolor}
\usepackage[colorlinks=true]{hyperref}
\hypersetup{
  citecolor=red,
  linkcolor=blue,
  pdftitle={The one-phase problem: nondegeneracy and uniqueness of two-ended solutions},
  pdfauthor={Yong Liu, Kelei Wang, Juncheng Wei, Wen Yang}
}

\newtheorem{theorem}{Theorem}[section]
\newtheorem{lemma}[theorem]{Lemma}
\newtheorem{proposition}[theorem]{Proposition}
\newtheorem{corollary}[theorem]{Corollary}
\theoremstyle{definition}

\theoremstyle{remark}
\newtheorem{remark}[theorem]{Remark}
\numberwithin{equation}{section}
\allowdisplaybreaks

\newcommand{\R}{\mathbb{R}}
\newcommand{\Sph}{\mathbb{S}}
\newcommand{\rad}{\mathcal{R}}
\newcommand{\hei}{\mathcal{Z}}
\newcommand{\Lop}{\mathcal{L}}
\newcommand{\Bop}{\mathcal{B}}
\newcommand{\Kc}{\mathcal{K}}
\DeclareMathOperator{\Span}{span}

\DeclareMathOperator{\divg}{div}

\makeatletter
\renewcommand{\maketag@@@}[1]{\hbox{\m@th\normalsize\normalfont#1}}
\makeatother

\author{Yong Liu}
\address[Yong Liu]{School of Mathematics and Statistics,
  Beijing Technology and Business University, Beijing, China}
\email{yliumath@btbu.edu.cn}

\author{Kelei Wang}
\address[Kelei Wang]{School of Mathematics and Statistics,
  Wuhan University, Wuhan 430072, China}
\email{wangkelei@whu.edu.cn}

\author{Juncheng Wei}
\address[Juncheng Wei]{Department of Mathematics,
  The Chinese University of Hong Kong, Shatin, Hong Kong}
\email{wei@math.cuhk.edu.hk}

\author{Wen Yang}
\address[Wen Yang]{Department of Mathematics, Faculty of Science,
  University of Macau, Taipa, Macao}
\email{wenyang@um.edu.mo}
\begin{document}

\title[Nondegeneracy and uniqueness for the one-phase problem]
  {The one-phase problem: nondegeneracy and
   uniqueness of two-ended solutions}

\begin{abstract}
For $n\ge3$, we study the axially symmetric two-ended solution of the
one-phase Bernoulli problem constructed by Liu, Wang and Wei.
Its Jacobi fields of finite Dirichlet energy are precisely the linear
combinations of the infinitesimal translations and dilation.
Up to rigid motions and Bernoulli dilations, it is the only classical
entire solution that depends on more than one variable and whose
positive phase has at least two unbounded connected components
outside some closed ball.
\end{abstract}

\date{} 

\maketitle

%======================================================================
\section{Introduction}\label{intro}
%======================================================================

Let $u\colon\R^n\to[0,\infty)$ be continuous. We set
\begin{equation*}
 \Omega=\{X\in\R^n:\ u(X)>0\},\qquad \Gamma=\partial\Omega .
\end{equation*}
We call $u$ a \emph{classical entire solution} of the Bernoulli
problem with one phase if $\Gamma$ is a smooth hypersurface,
$u\in C^\infty(\overline\Omega)$ and
\begin{equation}\label{bernoulli}
 \Delta u=0\quad\text{in }\Omega,\qquad
 u=0\quad\text{and}\quad |\nabla u|=1\quad\text{on }\Gamma .
\end{equation}  

The condition $|\nabla u|=1$ arises from the first variation of the
functional of Alt--Caffarelli~\cite{AC}:
\[
 J(v;U)=\int_U\bigl(|\nabla v|^2+\mathbf 1_{\{v>0\}}\bigr)\,dX .
\]
Rescaling a solution about a point of its free boundary leads
naturally to the study of entire solutions. The simplest one,
$u(X)=(X\cdot e)_+$ with $|e|=1$, is the local model at a regular
point. For minimizers, sufficient flatness of the free boundary
implies regularity~\cite{CS,Vel}. De Silva~\cite{DS} proved a flatness
theorem allowing a right hand side in the equation.
Once the boundary is regular, one can use $u$ as a coordinate,
as in the work of Kinderlehrer--Nirenberg~\cite{KN}. We shall also
use this change of variables on the ends of our solution. For limits
of classical solutions with a uniform Lipschitz bound, the
rectifiability and compactness theorem of
Kriventsov--Weiss~\cite[Theorem~1.3]{KrW} describes the measure
$\Delta u$ even when the limiting free boundary is singular.

In the plane, a model for a neck is the double hairpin
of Hauswirth--H\'elein--Pacard~\cite{HHP}. A conformal map from a
strip onto its positive phase describes both the solution and the
free boundary. For $|\operatorname{Im}\zeta|<\pi/2$ one has
\[
 F(\zeta)=\zeta+\sinh\zeta,\qquad
 u(F(\zeta))=\operatorname{Re}\cosh\zeta .
\]
Complex analysis also plays a central role in the work of
Khavinson--Lundberg--Teodorescu~\cite{KLT} on the planar problem.
Traizet~\cite{Tra} related the problem to minimal surfaces
and classified the solutions with a positive phase of finite
connectivity. Under the simple connectivity assumptions of
Jerison--Kamburov~\cite{JK}, the double hairpin also describes the
local geometry where two components of the free boundary approach
one another. For a connected positive phase and finite Morse index,
Basulto--Kamburov~\cite{BK} obtained precisely three possibilities:
a half plane, the exterior of a disk and the double hairpin.

In higher dimensions stability imposes strong restrictions on the
geometry. Stable homogeneous solutions of degree one are flat in
dimensions three and four~\cite{CJK,JS}. In dimension seven,
De Silva--Jerison~\cite{DJ} constructed a singular minimizing cone.
Dilations of suitable minimizers form ordered families near
minimizing cones~\cite{DJS}. A strong maximum principle for ordered
minimizers was proved in~\cite{ESV}. For entire solutions whose
free boundary is a continuous graph, Engelstein--Fern\'andez-Real--Yu~\cite{EFY}
proved flatness in low dimensions.

The rigidity of stable solutions extends beyond homogeneous
solutions. Kamburov--Wang~\cite{KW} proved a lower bound for the
growth of spherical averages at free boundary points of stable
solutions. In that estimate \emph{nondegeneracy} describes the growth of
$u$. In the present paper it describes the kernel of the linearized
problem. Note that entire stable classical solutions are flat in dimensions
three and four by~\cite{CFFS,FS}.

For solutions with two ends the geometric model is the catenoid.
Schoen~\cite{Schoen} characterized it among complete connected
minimal surfaces in $\R^3$ of finite total curvature with two
embedded ends. For the equation of Allen and Cahn in $\R^3$,
Gui--Liu--Wei~\cite{GLW} used continuation to construct a family
of axially symmetric solutions with two ends and varying logarithmic
growth rates. For the same equation in the plane,
Kowalczyk--Liu--Pacard~\cite{KLP,KLP2} studied solutions with
four ends. They excluded exponentially decaying Jacobi fields
in $W^{2,2}(\R^2)$ and proved uniqueness at a fixed angle for
even solutions with almost parallel ends. These results illustrate
the distinction between the linear and the nonlinear questions.
In a related free boundary problem with two prescribed boundary
values, Liu--Wang--Wei~\cite{LWWmin} constructed solutions near
catenoids.

For \eqref{bernoulli}, Liu--Wang--Wei~\cite{LWW} constructed
an axially symmetric solution in every dimension $n\ge3$. Their
construction starts with a regularized variational problem on
bounded domains. They obtain solutions by the mountain pass
theorem and pass to the limit as the regularization parameter
tends to zero and the domains increase. Both $\Omega$ and $\Gamma$
have two ends, while the zero set has one.
To describe the geometry, let $X=(y,z)\in\R^{n-1}\times\R$, $r=|y|$ and
$m=n-2$. After a dilation, the zero set of the solution of~\cite{LWW} is
\begin{equation}\label{zeroSet}
 \R^n\setminus\Omega
  =\bigl\{(y,z)\in\R^n:\ |y|\ge b,\ |z|\le g(|y|)\bigr\},
\end{equation}
where $b>0$ is the radius of the neck and $g$ is an increasing function
with $g(b)=0$ such that $\lim_{r\to\infty}r^m g'(r)$ exists in
$[0,\infty)$. The two sheets $z=\pm g(r)$ meet along the sphere
$\{r=b,\ z=0\}$. Fern\'andez-Real--Florit-Simon--Serra~\cite[Remarks~1.4
and~1.5]{FFS} obtained a more precise description of the ends.
There exist $a,c>0$ such that for every $\alpha\in(0,1)$,
\[
 g(r)=a-cr^{2-n}+O(r^{1-n-\alpha})\qquad\text{as }r\to\infty .
\]
In particular the two sheets are asymptotic to the parallel planes
$z=\pm a$, even in dimension three.

To obtain symmetry, the authors of~\cite{FFS} improve flatness on
successive annuli and then use the method of moving planes, as in
the work of Schoen~\cite{Schoen} and Serrin~\cite{Serrin}.
The results of~\cite{FFS,LZ} reduce the classification of solutions
of finite Morse index in dimensions three through six to the radial
case and an axially symmetric case with two ends, apart from
solutions depending on one variable.

\subsection{The linearized problem}

Let $\nu=-\nabla u$ be the unit normal pointing out of $\Omega$ and
let $H=-\divg_\Gamma\nu$ be the sum of the principal curvatures.
For a smooth family of solutions $u_\varepsilon$ with $u_0=u$,
the trace of $\phi=\partial_\varepsilon u_\varepsilon|_{\varepsilon=0}$
is the normal velocity of the free boundary. With our choice of
normal, the linearized problem of Jerison--Savin~\cite[Section~2.2,
(2.3)]{JS} reads
\begin{equation}\label{jacobi}
 \Delta\phi=0\quad\text{in }\Omega,\qquad
 \partial_\nu\phi=H\phi\quad\text{on }\Gamma .
\end{equation}
We call any $\phi\in C^\infty(\overline\Omega)$ satisfying
\eqref{jacobi} a \emph{Jacobi field}. This definition requires
only the linearized equations. Translations of $u$ induce the fields
$\partial_{y_1}u,\ldots,\partial_{y_{n-1}}u,\partial_zu$.
The derivative of $\lambda u(X/\lambda)$ at $\lambda=1$ is the
infinitesimal dilation
\begin{equation*}
 Z=u-X\cdot\nabla u .
\end{equation*}

\subsection{Nondegeneracy}

A Jacobi field $\phi$ has \emph{finite Dirichlet energy} if
$\nabla\phi\in L^2(\Omega)$. With $\Sph^m$ the unit sphere in $\R^{n-1}$,
we say that $\phi$ has \emph{decaying traces} if
\begin{equation}\label{decay}
 \lim_{r\to\infty}\ \sup_{\omega\in\Sph^m}|\phi(r\omega,g(r))|=0
 \quad\text{and}\quad
 \lim_{r\to\infty}\ \sup_{\omega\in\Sph^m}|\phi(r\omega,-g(r))|=0.
\end{equation}
Thus the normal displacement tends uniformly to zero on each sheet.
To formulate the result in the Dirichlet norm, let
\[
 \Kc_0=\{v\in C^\infty(\overline\Omega):\ \Delta v=0\text{ in }\Omega,\
 \nabla v\in L^2(\Omega),\ v\text{ satisfies }\eqref{decay}\}.
\]
Since $\Omega$ is connected and the only constant satisfying
\eqref{decay} is zero, $\|\nabla v\|_{L^2(\Omega)}$ is a norm
on $\Kc_0$. Let $\Kc$ be its completion. In Section~\ref{proof}
we represent each element of $\Kc$ by a function $v$ such that
$\nabla v\in L^2(\Omega)$ and $v\in H^1(\Omega\cap B_\rho(0))$
for every $\rho>0$. Its traces tend to zero in mean on both ends.
We impose the Robin condition on this completion by calling $v$
a Jacobi field in $\Kc$ if
\begin{equation}\label{weakjac}
 \int_\Omega\nabla v\cdot\nabla\zeta\,dX=\int_\Gamma Hv\zeta\,d\sigma
 \qquad\text{for every }\zeta\in C_c^\infty(\R^n).
\end{equation}
Our first result is the following.

\begin{theorem}\label{main}
Let $n\ge3$ and let $u$ be the solution of
Liu--Wang--Wei~\cite{LWW} with zero set as in~\eqref{zeroSet}.
\begin{enumerate}
\item[(i)] Every Jacobi field $\phi\in C^\infty(\overline\Omega)$ with
 $\nabla\phi\in L^2(\Omega)$ belongs to
 \[
  \Span\{\partial_{y_1}u,\ldots,\partial_{y_{n-1}}u,\ \partial_zu,\ Z\}.
 \]
\item[(ii)] A Jacobi field $\phi\in C^\infty(\overline\Omega)$ has finite
 Dirichlet energy and decaying traces if and only if
 \[
  \phi\in\Span\{\partial_{y_1}u,\ldots,\partial_{y_{n-1}}u\}.
 \]
 This space has dimension $n-1$.
\item[(iii)] The Jacobi fields in $\Kc$ are exactly the elements of
 $\Span\{\partial_{y_1}u,\ldots,\partial_{y_{n-1}}u\}$.
\end{enumerate}
\end{theorem}

Every infinitesimal horizontal translation has zero spherical mean
at fixed $(r,z)$. Part~(ii) therefore has the following consequence.

\begin{corollary}\label{axvanish}
Let $n\ge3$. Every axially symmetric Jacobi field
$\phi\in C^\infty(\overline\Omega)$ with $\nabla\phi\in L^2(\Omega)$ and
decaying traces vanishes identically, regardless of its parity in $z$.
\end{corollary}

The vertical translation and dilation both have finite energy.
Their traces satisfy
\[
 \lim_{r\to\infty}(cZ+\beta u_z)(r\omega,\pm g(r))=-ac\pm\beta .
\]
Since $a>0$, the two conditions in~\eqref{decay} exclude every
nonzero linear combination of these fields.

\subsection{Uniqueness and classification}
 We regard solutions as equivalent under rigid
motions and Bernoulli dilations $v(X)\mapsto\rho v(X/\rho)$,
$\rho>0$.  

\begin{theorem}\label{global}
Let $n\ge3$ and let $v$ be a classical entire solution of
\eqref{bernoulli} depending on more than one variable. Suppose that for
some $R_0>0$ the set
\[
             \{v>0\}\setminus\overline{B_{R_0}(0)}
\]
has at least two unbounded connected components. Then there exist
$\rho>0$, $X_0\in\R^n$ and $A\in O(n)$ such that
\[
             v(X)=\rho\,u\bigl(A(X-X_0)/\rho\bigr),
\]
where $u$ is the solution of~\cite{LWW}.
\end{theorem}

The restriction on the number of variables is necessary:
$(|z|-a)_+$ has two unbounded positive components for every $a>0$.
Axial symmetry alone also allows other geometries. In $\R^3$ the
solution $(\log |y|)_+$, extended by zero for $|y|\le1$, has a
cylindrical free boundary.

For a solution $v$ write $\Omega_v=\{v>0\}$,
$\Gamma_v=\partial\Omega_v$ and $H_v=-\divg_{\Gamma_v}\nu_v$, where
$\nu_v$ is the outward unit normal. The Morse index $\operatorname{ind}(v)$
is the maximal
dimension, possibly infinite, of a subspace of
$C_c^\infty(\overline{\Omega_v})$ on which
\[
 Q_v(f)=\int_{\Omega_v}|\nabla f|^2\,dX
             -\int_{\Gamma_v}H_v f^2\,d\sigma
\]
is negative definite.  

\begin{corollary}\label{classify}
Let $n\ge3$ and let $v$ be a classical entire solution of
\eqref{bernoulli} depending on more than one variable. Assume either
\[
  \int_{\Gamma_v}|H_v|^{n-1}\,d\sigma<\infty,
  \qquad\text{or}\qquad
  3\le n\le6\quad\text{and}\quad \operatorname{ind}(v)<\infty .
\]
Then, up to rigid motions and Bernoulli dilations, $v$ is either
the solution in the exterior of the unit ball
\[
 v_{\rm ball}(X)=
 \begin{cases}
  0,& |X|\le1,\\
  \dfrac{1-|X|^{2-n}}{n-2},& |X|>1,
 \end{cases}
\]
or the solution $u$ of~\cite{LWW}. The latter has finite
Morse index in every dimension $n\ge3$.
\end{corollary}

The horizontal translations in Theorem~\ref{main}(ii) preserve the
limiting heights of the level sets. Let us specify the sense in
which these heights determine $u$ up to horizontal translation.

For a classical solution $v$ let
\[
 \mathcal S(v)=\{(y,z,t): (y,z)\in\overline{\{v>0\}},\ t=v(y,z)\},
 \qquad Y=(y,t),\qquad D_R=\{t>0,\ |Y|>R\}.
\]
On the two ends of $\mathcal S(u)$ one can use $Y$ as coordinates
and write $z=\sigma P_u^\sigma(Y)$, $\sigma\in\{+1,-1\}$.
By the expansion in \cite[Remarks~1.4--1.5]{FFS},
$P_u^\sigma(Y)=t+a+o(1)$ uniformly as $|Y|\to\infty$.

\begin{corollary}\label{fixed}
Let $v$ be a classical entire solution. Suppose that for all
sufficiently large $|Y|$ the whole of
$\mathcal S(v)$ consists of two continuous graphs
$z=\sigma P_v^\sigma(Y)$ with $P_v^\sigma(Y)=t+a+o(1)$ uniformly
as $|Y|\to\infty$, where $a>0$ is the limiting height of $u$.
Then
\[
 v(y,z)=(|z|-a)_+
 \quad\text{or}\quad
 v(y,z)=u(y-c,z)\quad\text{for some }c\in\R^{n-1}.
\]
If $v(0,0)>0$ and $\nabla_yv(0,0)=0$, then $v=u$.
\end{corollary}

\subsection{Ideas of the proofs}

The linear and nonlinear problems lead to the same
deformation of the radius. For the linear problem we expand the field in
spherical harmonics in $y$. The horizontal translations share the
positive radial factor $-u_r$. After division by this function, the
energy identity for degree $\ell\ge1$ contains the coefficient
$\ell(\ell+m-1)-m=(\ell-1)(\ell+m)$. It excludes all degrees
above one and determines the fields of degree one. For $\ell=0$
the coefficient is negative.

For this axially symmetric mode we use the potential $t=u$ and the stream
function $s$ as coordinates. On the upper free boundary, $s$ is
the area of the portion between the neck and the parallel at radius $r$, divided by
$|\Sph^m|$. Thus two solutions can be compared at equal values of
$(t,s)$ even when their free boundaries differ. If $\rad(t,s)$
denotes the radius, the deformation
\[
 \rad(t,s)\longmapsto\lambda\rad(t,\lambda^{-m}s)
\]
preserves the interior equation and changes the squared boundary
datum from $1$ to $\lambda^2$. Its derivative at $\lambda=1$ is
positive. Dividing the radial displacement of a Jacobi field by
this derivative allows us to apply the maximum principle after
subtracting the dilation field with the same value at the origin.

For $\lambda>1$ the strict boundary inequality prevents contact
between the two radii on the free boundary. We can then order
the radii by the values of the solutions at the origin. This is
the step from axial symmetry to uniqueness. To obtain symmetry from
the hypothesis of Theorem~\ref{global}, we show that both unbounded
pieces survive in a blowdown. The equality case in the inequality
of Friedland and Hayman~\cite[Theorem~1.1]{BJ} and the Bernoulli
condition lead to two complementary half spaces with unit slopes.
The symmetry result of~\cite[Remark~1.3]{FFS} then applies.

This paper is organized as follows.
Section~\ref{prelim} describes the solution and its ends, and
Section~\ref{stream} treats axially symmetric Jacobi fields.
Section~\ref{proof} completes the proof of nondegeneracy, and
Section~\ref{globproof} proves the uniqueness and classification results. 

\section{Geometry of the solution and estimates on its ends}\label{prelim}

Throughout the paper $n\ge3$ and $m=n-2\ge1$. We write
$X=(y,z)\in\R^{n-1}\times\R$ and $r=|y|$, and for $y\ne0$ we put
$\omega=\frac{y}{r}\in\Sph^m$. We denote by $e_1$ the first coordinate
vector of $\R^{n-1}$ and by $e_z=(0,1)\in\R^{n-1}\times\R$ the vertical
unit vector. We use $B_\rho(P)$ for the open ball of radius $\rho$
about $P$ in the Euclidean space under consideration. The constant
$C$ may change from line to line and depends only on $n$ and $u$
unless we indicate further dependence.

A function $f$ defined on a rotationally invariant subset of $\R^n$ is
called axially symmetric if $f(y,z)$ depends only on $(|y|,z)$.
In that case we regard $f(r,z)$ as a function on $\{r\ge0\}$.
For functions of $(r,z)$ we denote by $\nabla$, $D^2$ and
$\Delta_2=\partial_r^2+\partial_z^2$ the gradient, the Hessian and the
Laplacian in the two variables $(r,z)$, and we write partial
derivatives as subscripts, for instance $u_r=\partial_ru$. For an
axially symmetric function $f$ of class $C^2$ we have, at points with
$r>0$,
\begin{equation}\label{axlap}
 \Delta f=\Delta_2f+\frac{m}{r}f_r=\frac{1}{r^m}\nabla\cdot(r^m\nabla f),
 \qquad |\nabla_X f|^2=f_r^2+f_z^2 ,
\end{equation}
where $\nabla_X$ is the gradient in $\R^n$.

We use the following properties of the solution constructed by
Liu--Wang--Wei~\cite[Theorem~1, parts~(I) to~(III)]{LWW}. 

\begin{proposition}\label{LWW}
There exist a classical entire solution $u$ of \eqref{bernoulli} in
$\R^n$ and a function $g\in C([b,\infty))\cap C^\infty((b,\infty))$
with the following properties.
\begin{enumerate}
\item[(a)] $u(y,z)$ depends only on $|y|$ and $|z|$.
\item[(b)] The zero set has the form \eqref{zeroSet}. The function $g$
 is strictly increasing, $g(b)=0$, and the limit $\lim_{r\to\infty}r^mg'(r)$
 exists in $[0,\infty)$.
\item[(c)] $u_r<0$ in $\{(y,z)\in\Omega:\ y\ne0\}$ and $u_z>0$ in
 $\{(y,z)\in\Omega:\ z>0\}$.
\end{enumerate}
\end{proposition}

From now on $u$ denotes this solution. By~\eqref{zeroSet},
\begin{equation}\label{omega}
 \Omega=\{(y,z)\in\R^n:\ |y|<b\}\cup
 \{(y,z)\in\R^n:\ |y|\ge b,\ |z|>g(|y|)\},\qquad
 \Gamma=\Gamma_+\cup\Gamma_-,
\end{equation}
where $\Gamma_\pm=\{(y,\pm g(|y|))\in\R^n:\ |y|\ge b\}$. In particular
$0\in\Omega$, and since $u$ is even in $y$ and in $z$,
\begin{equation}\label{origin}
 u(0)>0,\qquad \nabla u(0)=0 .
\end{equation}
As in Section~\ref{intro}, $\nu=-\nabla u$ is the unit normal to $\Gamma$
pointing out of $\Omega$ and $H=-\divg_\Gamma\nu$.

The meridian sets associated with $\Omega$ and $\Gamma$ are
\[
 M=\{(r,z)\in[0,\infty)\times\R:\ (re_1,z)\in\Omega\},\qquad
 D=\{(r,z)\in M:\ r>0\},
\]
\[
 \gamma=\{(r,z)\in[b,\infty)\times\R:\ |z|=g(r)\}.
\]
The set $D$ is connected, and $\gamma$ is its boundary in the open
set $(0,\infty)\times\R$. For any axially symmetric integrable
function $F$ on $\Omega$, we integrate in polar coordinates in $y$:
\begin{equation}\label{polar}
 \int_\Omega F\,dX=|\Sph^m|\int_D F(r,z)\,r^m\,dr\,dz .
\end{equation}
Since $g$ is strictly increasing, we have
\begin{equation}\label{segment}
 \text{if }(r,z)\in D\cup\gamma\text{ and }0\le x<r,
 \text{ then }(x,z)\in M .
\end{equation}
Indeed, if $x<b$ then $(x,z)\in M$ by~\eqref{omega}, and if
$b\le x<r$ then $g(x)<g(r)\le|z|$.

Jerison--Savin~\cite[Sections~2.1 and~2.2]{JS} use the normal
$-\nu$. Reversing the normal preserves the following two identities
and changes the sign of the first normal derivative in the Robin
condition.

\begin{lemma}\label{hessian}
For $X\in\Gamma$ and $\tau\in T_X\Gamma$,
\[
 D^2u(X)(\nu,\tau)=0,\qquad D^2u(X)(\nu,\nu)=-H(X).
\]
\end{lemma}

The translation and dilation fields are described in
\cite[Section~2.2]{JS} and \cite[proofs of Lemmas~6.4--6.5]{FS}.
The fields follow from invariance of the equation alone. Stability
enters the subsequent estimates in~\cite{FS}. In the notation of
Lemma~6.5 there, $Z=-|p|A_p-p\cdot\nabla u$ for any $p\ne0$.
Proposition~\ref{LWW}(a) also determines their symmetries.

\begin{lemma}\label{symmetry}
The functions $u_{y_1},\ldots,u_{y_{n-1}}$, $u_z$ and $Z=u-X\cdot\nabla u$
are smooth Jacobi fields. On $\Gamma$ one has $Z=X\cdot\nu$.
Both $u_z$ and $Z$ are axially symmetric, $u_z$ is odd in $z$,
$Z$ is even in $z$, and
\begin{equation}\label{uyi}
 u_{y_i}(y,z)=u_r(|y|,z)\,\frac{y_i}{|y|}\qquad\text{for }y\ne0 .
\end{equation}
\end{lemma}

\begin{remark}\label{weak}
If $\phi$ satisfies $\phi\in H^1(\Omega\cap B_\rho(0))$ for every
$\rho>0$ and the weak form \eqref{weakjac}, then $\phi$ is harmonic
in $\Omega$, and the regularity theory for the conormal derivative
problem on smooth boundary portions~\cite{Lie}, followed by the Schauder
theory for oblique derivative problems \cite[Section~6.7]{GT}, shows
that $\phi\in C^\infty(\overline\Omega)$. Hence $\phi$ is a Jacobi field in
the classical sense.
\end{remark}

For $R_0>\max\{1,2b,2a\}$ sufficiently large,
let $E_\pm=\{X\in\Omega:\ \pm z>0,\ |X|>R_0\}$. By \eqref{omega},
\begin{equation*}
 \Omega\setminus\overline{B_{R_0}(0)}=E_+\cup E_- .
\end{equation*}
By Fern\'andez-Real--Florit-Simon--Serra~\cite[Remarks~1.4 and~1.5]{FFS},
in every dimension $n\ge3$,
\begin{equation}\label{enddata}
 \begin{gathered}
 u(X)=|z|-a+O(|X|^{2-n}) \quad\text{in }E_+\cup E_-,\\
 g(r)=a+O(r^{2-n}),\qquad
 0<g'(r)=O(r^{1-n}),\qquad g''(r)=O(r^{-n}).
 \end{gathered}
\end{equation}
Here $g'(r)>0$ for all $r>b$. The global gradient bound and the
mean curvature identity of \cite[Lemmas~3.2 and~3.12]{CFFS} read,
with our outward normal,
\begin{equation}\label{gradH}
 |\nabla u|\le1\quad\text{in }\overline\Omega,\qquad
 H=\tfrac12\partial_\nu|\nabla u|^2\ge0\quad\text{on }\Gamma .
\end{equation}
In particular $u(X)\le u(0)+|X|$.

\begin{proposition}\label{gradient}
On $\overline{E_\pm}$ one has
\[
 |\nabla u(X)\mp e_z|+|X|\,|D^2u(X)|\le C|X|^{1-n}.
\]
\end{proposition}

\begin{proof}
For $X=(y,z)\in E_\pm$ set
\[
 \rho=\frac{|X|}{4},\qquad U(\xi)=\rho^{-1}u_\pm(X+\rho\xi),
 \qquad u_\pm=u\,\mathbf 1_{\{\pm z>0\}} .
\]
For $R_0$ large, $B_\rho(X)\subset\R^n\setminus B_{2b}(0)$, so
$U$ is a classical solution in $B_1$ by \eqref{omega}. By \eqref{enddata},
\[
 \int_{B_1\cap\{U>0\}}
 \left|U(\xi)-(\pm e_z)\cdot\xi-\frac{\pm z-a}{\rho}\right|\,d\xi
 \le C|X|^{1-n}.
\]
By Chan--Fern\'andez-Real--Figalli--Serra~\cite[Lemma~3.8]{CFFS},
\[
 |\nabla U(0)\mp e_z|+|D^2U(0)|\le C|X|^{1-n}.
\]
The result follows by scaling and continuity up to $\Gamma$.
\end{proof}

By Proposition~\ref{gradient} and the identity $\nabla Z=-D^2u\,X$,
\[
 |\nabla u_z|+|\nabla Z|\le(1+|X|)|D^2u|=O(|X|^{1-n}).
\]
Thus $u_z$ and $Z$ have finite Dirichlet energy for $n\ge3$.
For $r>0$ and any unit vector $\tau$ in $\R^{n-1}$ perpendicular
to $y$, radial symmetry in $y$ and Proposition~\ref{gradient} imply
\begin{equation}\label{radend}
 \frac{|u_r|}{r}=|D_y^2u(\tau,\tau)|\le C|X|^{-n}
 \qquad\text{for }X\in E_+\cup E_- .
\end{equation}
On either sheet $H=O(r^{-n})$ by Lemma~\ref{hessian} and
Proposition~\ref{gradient}. See also
\cite[proof of Corollary~1.4 and Remark~1.5]{BKper}.
Since the area element is $\sqrt{1+g'(r)^2}\,r^{n-2}\,dr\,d\omega$, we have
\begin{equation}\label{Hmass}
 \int_\Gamma H\,d\sigma<\infty .
\end{equation}

%======================================================================
\section{Stream coordinates and axially symmetric Jacobi fields}\label{stream}
%======================================================================

We shall prove that every axially symmetric Jacobi field of finite
Dirichlet energy is a linear combination of $Z$ and $u_z$.
Following the theory of axially symmetric potentials~\cite{Wein}, we
use $u$ and its stream function as local coordinates. Keeping these
coordinates fixed, we study the variation of the radius. We divide
this variation by a positive function induced by dilation.
Lemma~\ref{extend} extends the quotient equation across the axis
away from the origin, and Lemma~\ref{barrier} supplies a barrier
at the origin.

Let $f\in C^\infty(\overline\Omega)$ be axially symmetric and harmonic in
$\Omega$. By \eqref{axlap}, its restriction to the meridian satisfies
\begin{equation}\label{divform}
 \partial_r(r^mf_r)+\partial_z(r^mf_z)=0\qquad\text{in }D .
\end{equation}
We use this identity to associate a stream function with $f$.

\begin{lemma}\label{streamfn}
For $f$ as above and $(r,z)\in M\cup\gamma$, let
\[
 S_f(r,z)=\int_0^r x^mf_z(x,z)\,dx.
\]
Then $S_f$ is continuous on $M\cup\gamma$, smooth on $D$ up to $\gamma$,
$S_f(0,z)=0$, and
\begin{equation}\label{streamrel}
 \partial_rS_f=r^mf_z,\qquad \partial_zS_f=-r^mf_r\qquad
 \text{on }D\cup\gamma .
\end{equation}
Moreover, for $r>0$,
\begin{equation}\label{streamavg}
 \frac{S_f(r,z)}{r^{m+1}}=\int_0^1x^mf_z(rx,z)\,dx,\qquad
 |S_f(r,z)|\le\frac{r^{m+1}}{m+1}\max_{0\le x\le r}|f_z(x,z)| .
\end{equation}
\end{lemma}

\begin{proof}
By \eqref{segment}, $(x,z)\in M$ for $0\le x<r$. Since
$m\ge1$ and $f$ is smooth up to $\gamma$, \eqref{divform} implies
\[
 \partial_r S_f=r^mf_z,\qquad
 \partial_z S_f=\int_0^r x^mf_{zz}(x,z)\,dx
 =-\bigl[x^mf_x(x,z)\bigr]_0^r=-r^mf_r .
\]
Thus \eqref{streamrel} extends smoothly to $\gamma$. The substitution
$x=r\xi$ proves \eqref{streamavg}.
\end{proof}

We write $s=S_u$ for the stream function of $u$. By \eqref{streamrel},
\begin{equation}\label{sgrad}
 \nabla s=r^m(u_z,-u_r),\qquad \nabla u\cdot\nabla s=0,\qquad
 |\nabla s|^2=r^{2m}|\nabla u|^2 ,
\end{equation}
and since $u$ solves \eqref{axlap} with $\Delta u=0$,
\begin{equation}\label{laps}
 \Delta_2u=-\frac{m}{r}u_r,\qquad \Delta_2s=mr^{m-1}u_z .
\end{equation}

The coordinate $s$ has a geometric interpretation. In polar coordinates,
\[
 |\Sph^m|s(r,z)=\int_{\{|y|\le r\}}u_z(y,z)\,dy .
\]
On the upper sheet, $\nabla u=(-g',1)/\sqrt{1+(g')^2}$ in the meridian
plane. Integrating $\frac{d}{dr}s(r,g(r))=r^m\sqrt{1+g'(r)^2}$
and using $s(b,0)=0$, we find
\[
 |\Sph^m|s(r,g(r))
 =|\Sph^m|\int_b^r x^m\sqrt{1+g'(x)^2}\,dx .
\]
Thus $|\Sph^m|s$ measures area along the upper sheet from the neck.
We derive the equation for the inverse radius in a form that applies
both to $(u,s)$ and to its perturbations.

\begin{lemma}\label{chart}
Let $U\subset D$ be open, and let $\tau,\sigma\in C^\infty(U)$ satisfy
\begin{equation}\label{CR}
 \sigma_r=r^m\tau_z,\qquad \sigma_z=-r^m\tau_r,\qquad
 \tau_r^2+\tau_z^2>0\qquad\text{in }U .
\end{equation}
Then every point of $U$ has a neighbourhood on which
$(r,z)\mapsto(t,s)=(\tau,\sigma)$ is a diffeomorphism onto an open set.
Its inverse $(t,s)\mapsto(\rad(t,s),\hei(t,s))$ satisfies
\begin{equation}\label{inverse}
 \rad_t=\frac{\tau_r}{|\nabla\tau|^2},\qquad
 \rad_s=\frac{\tau_z}{r^m|\nabla\tau|^2},\qquad
 \hei_t=\frac{\tau_z}{|\nabla\tau|^2},\qquad
 \hei_s=-\frac{\tau_r}{r^m|\nabla\tau|^2},
\end{equation}
where the right hand sides are evaluated at $(r,z)=(\rad,\hei)(t,s)$.
In particular $\hei_t=\rad^m\rad_s$, $\hei_s=-\rad^{-m}\rad_t$, and
\begin{equation}\label{nonlinear}
 (\rad^{-m}\rad_t)_t+(\rad^m\rad_s)_s=0,\qquad
 \rad_t^2+\rad^{2m}\rad_s^2=\frac{1}{|\nabla\tau|^2}\circ(\rad,\hei).
\end{equation}
\end{lemma}

\begin{proof}
By \eqref{CR}, $\det D(\tau,\sigma)=-r^m|\nabla\tau|^2<0$.
By the inverse function theorem the map is locally invertible,
and inverting its Jacobian matrix proves \eqref{inverse}. Hence
\[
 (\rad^{-m}\rad_t)_t+(\rad^m\rad_s)_s=-\hei_{st}+\hei_{ts}=0,\qquad
 \rad_t^2+\rad^{2m}\rad_s^2
 =\frac{\tau_r^2+\tau_z^2}{|\nabla\tau|^4},
\]
which proves \eqref{nonlinear}.
\end{proof}

Since $u_r<0$ in $D$ by Proposition~\ref{LWW}(c),
Lemma~\ref{streamfn} implies \eqref{CR} for $(\tau,\sigma)=(u,s)$.
By \eqref{inverse}, the coordinate vector fields on $D$ are
\begin{equation*}
 \partial_t=\frac{1}{|\nabla u|^2}\,(u_r\partial_r+u_z\partial_z),\qquad
 \partial_s=\frac{1}{r^m|\nabla u|^2}\,(u_z\partial_r-u_r\partial_z)
\end{equation*}
and commute in every chart of Lemma~\ref{chart}. For $p\in C^1(D)$,
\eqref{sgrad} implies
\begin{equation}\label{tsder}
 \partial_tp=\frac{\nabla u\cdot\nabla p}{|\nabla u|^2},\qquad
 \partial_sp=\frac{\nabla s\cdot\nabla p}{r^{2m}|\nabla u|^2}.
\end{equation}
With $p_t=\partial_tp$ and $p_s=\partial_sp$, we set
\begin{equation}\label{Lop}
 \Lop p=\partial_t^2(r^{-m}p)+\partial_s^2(r^mp),\qquad p\in C^2(D).
\end{equation}
This is the linearization of the first equation in \eqref{nonlinear}
at $\rad$. Indeed, for any variation $p$ of $\rad$, the product rule reads
\[
 \delta(\rad^{-m}\rad_t)=(\rad^{-m}p)_t,\qquad
 \delta(\rad^m\rad_s)=(\rad^mp)_s .
\]
Since the equation is invariant under translations of $t$ and $s$,
differentiation in these variables shows that
$\Lop\rad_t=\Lop\rad_s=0$. By \eqref{inverse},
\begin{equation}\label{Rts}
 \Lop\Bigl(\frac{u_r}{|\nabla u|^2}\Bigr)=0,\qquad
 \Lop\Bigl(\frac{u_z}{r^m|\nabla u|^2}\Bigr)=0\qquad\text{in }D .
\end{equation}

For an axially symmetric harmonic function $f$ we vary the potential
by $\varepsilon f$ while keeping $(t,s)$ fixed. The resulting
displacements of the radius and height are
\begin{equation}\label{move}
 d_f=-\frac{fu_r+r^{-m}S_fu_z}{|\nabla u|^2},\qquad
 e_f=\frac{-fu_z+r^{-m}S_fu_r}{|\nabla u|^2},\qquad
 V_f=(d_f,e_f)
\end{equation}
on $D\cup\gamma$. To express the variation of the speed, we set
\begin{equation*}
 \Bop p=\frac{p_r}{|\nabla u|^2}+\frac{m\,u_z^2}{r|\nabla u|^4}\,p,
 \qquad p\in C^1(D\cup\gamma).
\end{equation*}
On $\gamma$, $|\nabla u|=1$ and hence $\Bop p=p_r+\frac{mu_z^2}{r}p$.
In stream coordinates, $2\Bop d_f$ is the variation of $|\nabla u|^{-2}$.

\begin{lemma}\label{variation}
Let $f\in C^\infty(\overline\Omega)$ be axially symmetric and harmonic in
$\Omega$. Then
\begin{enumerate}
\item[(i)] $u_rd_f+u_ze_f=-f$ and $r^m(u_zd_f-u_re_f)=-S_f$ on
 $D\cup\gamma$.
\item[(ii)] $\Lop d_f=0$ in $D$.
\item[(iii)] On $D\cup\gamma$,
 \[
  \Bop d_f=-\frac{\nabla u\cdot(\nabla f+D^2u\,V_f)}{|\nabla u|^4}.
 \]
\item[(iv)] If, in addition, $f$ is a Jacobi field, then $\Bop d_f=0$ on
 $\gamma$.
\end{enumerate}
In particular, for $f\equiv1$ we have $S_1=0$ and
\begin{equation}\label{d1}
 d_1=-\frac{u_r}{|\nabla u|^2}>0\qquad\text{in }D .
\end{equation}
\end{lemma}

\begin{proof}
(i) By \eqref{sgrad} and \eqref{move},
$D(u,s)(d_f,e_f)^{\mathsf T}=-(f,S_f)^{\mathsf T}$.

(ii) and (iii). By Lemma~\ref{streamfn},
$(\tau_\varepsilon,\sigma_\varepsilon)=(u,s)+\varepsilon(f,S_f)$
satisfies the first two equations in \eqref{CR}. At each $P_0\in D$,
$\det D(u,s)(P_0)\ne0$. By the inverse function theorem with parameter,
the maps admit smooth local inverses
$(\rad_\varepsilon,\hei_\varepsilon)$ on a common neighbourhood of
$(u,s)(P_0)$ for $|\varepsilon|<\varepsilon_0$.
Differentiating
$(\tau_\varepsilon,\sigma_\varepsilon)\circ
(\rad_\varepsilon,\hei_\varepsilon)=(t,s)$ at fixed $(t,s)$
and using (i), we obtain
\begin{equation}\label{epsder}
 \left.\partial_\varepsilon(\rad_\varepsilon,\hei_\varepsilon)
 \right|_{\varepsilon=0}=V_f\circ(\rad_0,\hei_0).
\end{equation}
We differentiate \eqref{nonlinear} of Lemma~\ref{chart} at
$\varepsilon=0$. By \eqref{epsder} and \eqref{Lop}, the first equation
becomes $\Lop d_f=0$. For the second, we use \eqref{inverse} and
\eqref{tsder} to write
\[
 \begin{aligned}
 \Bop d_f
 &=\rad_t\partial_t d_f+\rad^{2m}\rad_s\partial_s d_f
   +m\rad^{2m-1}\rad_s^2d_f\\
 &=\left.\tfrac12\partial_\varepsilon
 \bigl(|\nabla\tau_\varepsilon|^{-2}\circ
 (\rad_\varepsilon,\hei_\varepsilon)\bigr)\right|_{\varepsilon=0}
 =-\frac{\nabla u\cdot(\nabla f+D^2u\,V_f)}{|\nabla u|^4}.
 \end{aligned}
\]
Here $(r,z)=(\rad_0,\hei_0)(t,s)$. Continuity extends (iii) to $\gamma$.

(iv) On $\gamma$, $V_f\cdot\nu=f$ by (i). Lemma~\ref{hessian}
and the Jacobi condition reduce (iii) to
\[
 \Bop d_f=\partial_\nu f+fD^2u(\nu,\nu)=\partial_\nu f-Hf=0 .
\]
Finally, \eqref{move} and Proposition~\ref{LWW}(c) imply \eqref{d1}.
\end{proof}

Unlike the Bernoulli dilation $\lambda u(X/\lambda)$, the rescaling
$u_\lambda(X)=u(X/\lambda)$ changes the boundary speed to $1/\lambda$
while preserving harmonicity. We use the radial displacement associated
with $\left.\partial_\lambda u_\lambda\right|_{\lambda=1}$ as a weight.

\begin{lemma}\label{weight}
Let $f_0=-X\cdot\nabla u=-(ru_r+zu_z)$ and $w=d_{f_0}$. Then
\begin{enumerate}
\item[(i)] $S_{f_0}=ms-rs_r-zs_z=ms-r^{m+1}u_z+r^mzu_r$,
\item[(ii)] on $D\cup\gamma$,
 \begin{equation}\label{w}
  w=r-\frac{m\,s\,u_z}{r^m|\nabla u|^2},
 \end{equation}
\item[(iii)] $\Lop w=0$ in $D$ and $\Bop w=1$ on $\gamma$.
\end{enumerate}
\end{lemma}

\begin{proof}
By Lemma~\ref{symmetry}, $f_0=Z-u$ is harmonic. At interior points,
for $\lambda$ near $1$, we substitute $x=\lambda\xi$ and differentiate at $\lambda=1$:
\[
 S_{u(\cdot/\lambda)}(r,z)=\lambda^m s(r/\lambda,z/\lambda)
 \quad\Longrightarrow\quad
 S_{f_0}=ms-rs_r-zs_z .
\]
Here $\partial_\lambda u(X/\lambda)|_{\lambda=1}=f_0(X)$.
The resulting identity extends to $\gamma$ by continuity.
Now \eqref{sgrad} and \eqref{move} imply (i) and (ii).

By parts (i) and (ii) of Lemma~\ref{variation}, $\Lop w=0$ in $D$ and
$((r,z)-V_{f_0})\cdot\nu=f_0-f_0=0$ on $\gamma$.
Since $\nabla f_0=-\nabla u-D^2u\,(r,z)$, Lemmas~\ref{variation}(iii)
and~\ref{hessian} imply
\[
 \Bop w=|\nabla u|^2+\nabla u\cdot D^2u\bigl((r,z)-V_{f_0}\bigr)=1
 \qquad\text{on }\gamma .
\]
\end{proof}

\begin{remark}\label{scaling}
In stream coordinates the inverse radius of $u_\lambda$ is
$\lambda\rad(t,\lambda^{-m}s)$ and the squared reciprocal of its
boundary speed is $\lambda^2$. Differentiating at $\lambda=1$ we find
$w=\rad-ms\rad_s$ in $D$ and
$\Bop w=\frac12\partial_\lambda(\lambda^2)|_{\lambda=1}=1$ on $\gamma$.
\end{remark}

\begin{lemma}\label{quotient}
Let $U\subset D$ be open, and let $p,q\in C^2(U)$ satisfy
$\Lop p=\Lop q=0$ and $q>0$ in $U$. Then $v=\frac{p}{q}$ satisfies
\begin{equation}\label{quotientEq}
 \Delta_2v+\frac{m+2}{r}\,v_r
 +\Bigl(2\nabla\log\frac{q}{r}-\frac{2m\,u_r}{r|\nabla u|^2}\nabla u\Bigr)
 \cdot\nabla v=0\qquad\text{in }U .
\end{equation}
\end{lemma}

\begin{proof}
Since $\Lop(qv)=\Lop q=0$ and $q>0$, the identity
$(\Lop(qv)-v\Lop q)/(r^{-m}q)=0$ expands to
\begin{equation}\label{quotts}
 v_{tt}+r^{2m}v_{ss}+2\bigl(\log(r^{-m}q)\bigr)_tv_t
 +2r^{2m}\bigl(\log(r^mq)\bigr)_sv_s=0 .
\end{equation}

For $a,b\in C^1(U)$, \eqref{sgrad} and \eqref{tsder} imply
\begin{equation}\label{orth}
 |\nabla u|^2\bigl(a_tb_t+r^{2m}a_sb_s\bigr)=\nabla a\cdot\nabla b .
\end{equation}
By \eqref{laps} and the chain rule,
\begin{equation}\label{lap2ts}
 \Delta_2v
 =|\nabla u|^2\bigl(v_{tt}+r^{2m}v_{ss}\bigr)
 -\frac{m}{r}\bigl(u_rv_t-r^mu_zv_s\bigr).
\end{equation}

Since $|\nabla u|^2(\rad_t,\rad_s)=(u_r,r^{-m}u_z)$ in inverse coordinates,
multiplication of \eqref{quotts} by $|\nabla u|^2$ reduces the terms
involving $\log r$ to $2m(r^mu_zv_s-u_rv_t)/r$.
Using \eqref{orth},
\eqref{lap2ts} and $v_r=u_rv_t+r^mu_zv_s$, we obtain
\[
 \begin{aligned}
 0&=\Delta_2v+2\nabla\log q\cdot\nabla v
    +\frac{m}{r}(r^mu_zv_s-u_rv_t)\\
  &=\Delta_2v+2\nabla\log q\cdot\nabla v
    +\frac{m}{r}\left(v_r-\frac{2u_r}{|\nabla u|^2}
      \nabla u\cdot\nabla v\right).
 \end{aligned}
\]
Since $\log q=\log(q/r)+\log r$, this is \eqref{quotientEq}.
\end{proof}

\begin{lemma}\label{positive}
The function $w$ has the following properties.
\begin{enumerate}
\item[(i)] $0<w\le r$ on $D\cup\gamma$.
\item[(ii)] $w\ge\frac{r}{m+1}$ on $\gamma$.
\item[(iii)] For every $\varepsilon>0$ there is $\rho_\varepsilon>0$ such
 that $w\ge(\frac{1}{m+1}-\varepsilon)\,r$ on
 $\{(r,z)\in D\cup\gamma:\ r^2+z^2\ge\rho_\varepsilon^2\}$.
\end{enumerate}
\end{lemma}

\begin{proof}
By \eqref{segment} and Proposition~\ref{LWW}(c), $z>0$ implies
$u_z(x,z)>0$ for $0\le x<r$. Since $s$ and $u_z$ are odd in $z$,
\begin{equation}\label{suz}
 s\,u_z\ge0\qquad\text{on }D\cup\gamma .
\end{equation}
By \eqref{gradH} and \eqref{streamavg}, $|s|\le r^{m+1}/(m+1)$.
Thus \eqref{w} and \eqref{suz} imply
\begin{equation}\label{wlower}
 1\ge\frac{w}{r}
 =1-\frac{m\,s\,u_z}{r^{m+1}|\nabla u|^2}
 \ge1-\frac{m}{(m+1)|\nabla u|}.
\end{equation}
Parts (ii) and (iii) follow from \eqref{wlower}, since
$|\nabla u|=1$ on $\gamma$ and $|\nabla u|\to1$ uniformly at infinity
by Proposition~\ref{gradient}.

By \eqref{segment}, horizontal segments join every point of
$D^+=D\cap\{z>0\}$ to $\{0<r<b,\ z>0\}$, so $D^+$ is connected.
By \eqref{Rts} and Lemma~\ref{weight},
\[
 q=\frac{u_z}{r^m|\nabla u|^2}>0,\qquad \Lop q=\Lop w=0
 \qquad\text{in }D^+ .
\]
Hence $\psi=w/q$ solves \eqref{quotientEq} by Lemma~\ref{quotient},
with locally bounded drift. By \eqref{w},
\begin{equation}\label{psi}
 \psi=\frac{r^{m+1}|\nabla u|^2}{u_z}-ms\ge-ms .
\end{equation}
Since $s=0$ on $\{rz=0\}\cap\partial D^+$, \eqref{psi} implies
$\liminf\psi\ge0$ there. By (ii) and (iii), $\psi>0$ near the rest
of $\partial D^+$ and at infinity. If $\psi$ takes a negative value, these bounds imply
that it attains its minimum in $D^+$. The same holds if $\psi\ge0$
vanishes somewhere in $D^+$. Both cases contradict the strong maximum
principle \cite[Theorem~3.5]{GT}. Thus $w>0$ in $D^+$.
Finally, $w(r,-z)=w(r,z)$ and $w(r,0)=r$.
\end{proof}

We next exclude positive local maxima and negative local minima of
$d_f/w$ on the free curve.

\begin{lemma}\label{oblique}
Let $f\in C^\infty(\overline\Omega)$ be an axially symmetric Jacobi field,
and let $v=d_f/w$. Then
\begin{enumerate}
\item[(i)] $w\,v_r+v=0$ on $\gamma$,
\item[(ii)] $v(P)\le0$ at every local maximum $P\in\gamma$ relative
to $D\cup\gamma$,
\item[(iii)] $v(P)\ge0$ at every local minimum $P\in\gamma$ relative
to $D\cup\gamma$.
\end{enumerate}
\end{lemma}

\begin{proof}
By Lemmas~\ref{variation}(iv) and~\ref{weight}(iii), on $\gamma$,
\[
 0=\Bop(wv)=w\,v_r+v\,\Bop w=w\,v_r+v .
\]
At a local maximum $P\in\gamma$, $\nabla v=(\partial_\nu v)\nu$
and $\partial_\nu v\ge0$. By continuity and Proposition~\ref{LWW}(c),
\[
 v_r(P)=-u_r(P)\partial_\nu v(P)\ge0,\qquad
 v(P)=-w(P)v_r(P)\le0 .
\]
For a minimum we apply (ii) to $-v=d_{-f}/w$.
\end{proof}

To apply the maximum principle to $v=d_f/w$, we first remove the
singularity of \eqref{quotientEq} along the axis away from the origin.
At the origin $\nabla u$ vanishes, and a separate barrier is needed.

Since $\partial_r^2+(m+2)r^{-1}\partial_r$ is the radial Laplacian
in $\R^{m+3}$, we extend a function $p$ of $(r,z)$ to
$\R^{m+4}=\R^{m+3}\times\R$ by setting
\[
 \hat p(\tilde y,z)=p(|\tilde y|,z),\qquad \tilde y\in\R^{m+3}.
\]
Let
\[
 \widehat\Omega=\{(\tilde y,z)\in\R^{m+3}\times\R:\
 (|\tilde y|,z)\in M\}\setminus\{0\},\qquad
 \widehat\Gamma=\{(\tilde y,z)\in\R^{m+3}\times\R:\ (|\tilde y|,z)\in\gamma\}.
\]
If $p\in C^2(D)$, then at points with $\tilde y\ne0$
\begin{equation}\label{liftlap}
 \Delta\hat p=\Bigl(\Delta_2p+\frac{m+2}{r}\,p_r\Bigr)^{\wedge},
\end{equation}
where $\Delta$ is the Laplacian in $\R^{m+4}$.

\begin{lemma}\label{extend}
Let $f\in C^\infty(\overline\Omega)$ be axially symmetric and harmonic in
$\Omega$, and let $v=\frac{d_f}{w}$ on $D\cup\gamma$. Then $\hat v$
extends to a function in $C^\infty(\widehat\Omega\cup\widehat\Gamma)$, and
there is a continuous vector field
$\hat b:\widehat\Omega\to\R^{m+4}$, independent of $f$, such that
\begin{equation}\label{liftedeq}
 \Delta\hat v+\hat b\cdot\nabla\hat v=0\qquad\text{in }\widehat\Omega .
\end{equation}
Moreover, $\frac{w}{r}$ extends continuously to the axis with
$\frac{w}{r}(0,z)=\frac{1}{m+1}$ for $z\neq0$.
\end{lemma}

\begin{proof}
By axial symmetry, $u$ and $f$ extend smoothly and evenly in $r$.
The same holds for
\[
 \frac{u_r}{r}=\int_0^1u_{rr}(\theta r,z)\,d\theta,\qquad
 \frac{S_f}{r^{m+1}}=\int_0^1x^mf_z(rx,z)\,dx
\]
by \eqref{streamavg}, also with $f=u$. By Proposition~\ref{LWW}(c),
$|\nabla u|>0$ on $M\setminus\{0\}$. Thus \eqref{w} and \eqref{move}
express both quotients below as smooth even functions away from the origin:
\[
 \frac{w}{r}=1-m\,\frac{s}{r^{m+1}}\frac{u_z}{|\nabla u|^2},\qquad
 \frac{d_f}{r}=-\frac{1}{|\nabla u|^2}
 \Bigl(f\,\frac{u_r}{r}+\frac{S_f}{r^{m+1}}\,u_z\Bigr).
\]
At $(0,z)$ with $z\ne0$, $s/r^{m+1}=u_z/(m+1)$ and $|\nabla u|^2=u_z^2$,
so $w/r=1/(m+1)$. By Lemma~\ref{positive}, $w/r>0$ throughout.
Consequently $v=(d_f/r)/(w/r)$ is smooth and even in $r$.
By Whitney~\cite{Whi}, with $z$ as a smooth parameter, $v$ is a
smooth function of $(r^2,z)$. Thus $\hat v\in
C^\infty(\widehat\Omega\cup\widehat\Gamma)$.

For the drift in \eqref{quotientEq}, set
\[
 (b_r,b_z)=2\nabla\log\frac{w}{r}-\frac{2m\,u_r}{r|\nabla u|^2}\nabla u .
\]
Since $b_r$ is smooth and odd, and $b_z$ smooth and even in $r$,
\[
 \hat b(\tilde y,z)=\left(\frac{b_r(r,z)}r\tilde y,b_z(r,z)\right),
 \qquad r=|\tilde y|,
\]
extends continuously to $(0,b_z(0,z))$ on the punctured axis.
By Lemmas~\ref{variation}(ii) and~\ref{weight}(iii),
$\Lop d_f=\Lop w=0$. For $\tilde y\ne0$, Lemma~\ref{quotient}
and \eqref{liftlap} imply
\[
 \Delta\hat v+\hat b\cdot\nabla\hat v
 =\Bigl(\Delta_2v+\frac{m+2}{r}v_r+b_rv_r+b_zv_z\Bigr)^\wedge=0 .
\]
Continuity extends \eqref{liftedeq} to the axis.
\end{proof}

At the origin we use $J=d_1/w$ as a barrier. By
Lemma~\ref{extend}, $\hat J$ solves the same equation as $\hat v$
on the punctured domain.

\begin{lemma}\label{barrier}
There is $\rho_0\in(0,b)$ with the following property. Let
$f\in C^\infty(\overline\Omega)$ be axially symmetric and harmonic in
$\Omega$ with $f(0)=0$, and let $v=\frac{d_f}{w}$. Then, for every
$\rho\in(0,\rho_0]$,
\[
 \sup_{B_\rho(0)\setminus\{0\}}|\hat v|\le\sup_{\partial B_\rho(0)}|\hat v| ,
\]
where $B_\rho(0)$ denotes the ball in $\R^{m+4}$.
\end{lemma}

\begin{proof}
By \eqref{omega}, \eqref{origin} and Proposition~\ref{LWW}(c),
$u_z$ is harmonic and positive
in $B_b(0)\cap\{z>0\}$, with $u_z(0)=0$. The boundary point lemma
\cite[Lemma~3.4]{GT} at $0$ implies $\kappa=u_{zz}(0)>0$.
Symmetry and $\Delta u(0)=0$ then imply
\[
 D^2u(0)=\operatorname{diag}\left(-\frac{\kappa}{m+1}I_{n-1},\kappa\right),
 \qquad
 \left(\frac{u_r}r,\frac{u_z}z\right)
 \longrightarrow\left(-\frac{\kappa}{m+1},\kappa\right).
\]
Indeed, $u_r(0,z)=u_z(r,0)=0$, so the quotients extend continuously.
We fix $0<\rho_0<b$ such that for $0<|(r,z)|\le\rho_0$,
\begin{equation}\label{hessbound}
 \frac{\kappa}{2(m+1)}\le-\frac{u_r}{r}\le\frac{2\kappa}{m+1},\qquad
 \frac{\kappa}{2}\le\frac{u_z}{z}\le2\kappa .
\end{equation}
Since $|\nabla u|\le2\kappa|(r,z)|$ by \eqref{hessbound} and $0<w\le r$ by
Lemma~\ref{positive}, \eqref{d1} implies, also on the axis by continuity,
\begin{equation}\label{Jlower}
 J=\frac{1}{|\nabla u|^2}\Bigl(-\frac{u_r}{r}\Bigr)\frac{r}{w}
 \ge\frac{1}{8(m+1)\kappa |(r,z)|^2}.
\end{equation}
Using $f(0)=0$, \eqref{move}, \eqref{streamavg} and \eqref{hessbound},
we obtain
\begin{equation}\label{vJ}
 \frac{|v|}{J}
 =\left|f+\frac{S_f}{r^{m+1}}\frac{r\,u_z}{u_r}\right|
 \le |f|+4|z|\sup_{B_{\rho_0}(0)}|f_z|
 \le C_f|(r,z)|.
\end{equation}

For $0<\rho\le\rho_0$ and $\varepsilon>0$ we choose
$0<\delta<\min\{\rho,\varepsilon/C_f\}$. By \eqref{vJ} and \eqref{Jlower},
\[
 \pm\hat v-\varepsilon\hat J\le
 \begin{cases}
  (C_f\delta-\varepsilon)\hat J\le0 &\text{on }\partial B_\delta(0),\\
  |\hat v| &\text{on }\partial B_\rho(0).
 \end{cases}
\]
Both functions solve \eqref{liftedeq} with bounded drift on the closed
annulus in $\widehat\Omega$. The maximum principle \cite[Theorem~3.1]{GT}
therefore implies
\[
 |\hat v|\le\sup_{\partial B_\rho(0)}|\hat v|+\varepsilon\hat J
 \qquad\text{in }B_\rho(0)\setminus\overline{B_\delta(0)} .
\]
Letting first $\delta\to0$ and then $\varepsilon\to0$ proves the result.
\end{proof}

A nonzero constant is harmonic and has zero Dirichlet energy but
does not decay at infinity. Here we need only the decay of $d_\phi/r$
along a sequence of large arcs.

\begin{lemma}\label{arcs}
Let $\phi\in C^\infty(\overline\Omega)$ be axially symmetric and harmonic
in $\Omega$ with $\nabla\phi\in L^2(\Omega)$. Then there are radii
$\rho_j\in[2^j,2^{j+1}]$, $j\ge1$, such that the arcs
\[
 \Sigma_j=\{(r,z)\in M\cup\gamma:\ |(r,z)|=\rho_j\}
\]
satisfy
\[
 \lim_{j\to\infty}\ \sup_{\Sigma_j}\frac{|d_\phi|}{r}=0 ,
\]
where $\frac{d_\phi}{r}$ is extended to the axis by continuity
(Lemma~\ref{extend}).
\end{lemma}

\begin{proof}
\emph{Estimates in a cone.}
Let $\rho=|(r,z)|$, $R_1=8R_0$ and
$K=\{(r,z)\in M:\rho\ge R_1,\ |z|\ge\rho/4\}$.
For $(r,z)\in K$ and $0\le x\le r$,
\[
 B=B_{\rho/8}((xe_1,z))\subset\{|X_n|>\rho/8\}\subset\Omega ,
 \qquad \rho/8\ge R_0>a .
\]
By the mean value property for $\nabla\phi$~\cite[Theorem~2.1]{GT},
\begin{equation}\label{conegrad}
 |\nabla\phi(x,z)|\le |B|^{-1}\int_B|\nabla\phi|\,dX
 \le C\rho^{-n/2}\|\nabla\phi\|_{L^2(\Omega)} .
\end{equation}
Integrating \eqref{conegrad} on the axis and then horizontally, we find
\[
 \begin{aligned}
 \sup_{z\in\R}|\phi(0,z)|
 &\le\max_{|z|\le R_1}|\phi(0,z)|
 +C\|\nabla\phi\|_{L^2(\Omega)}\int_{R_1}^\infty x^{-n/2}\,dx<\infty,\\
 |\phi(r,z)-\phi(0,z)|
 &\le Cr\rho^{-n/2}\|\nabla\phi\|_{L^2(\Omega)}
 \qquad\text{on }K .
 \end{aligned}
\]
Since $n>2$, \eqref{streamavg} and \eqref{conegrad} imply
\begin{equation}\label{conebound}
 \sup_K|\phi|\le C_\phi,\qquad
 \frac{|S_\phi|}{r^{m+1}}\le C\rho^{-n/2}\|\nabla\phi\|_{L^2(\Omega)}
 \quad\text{on }K\cap\{r>0\}.
\end{equation}

\emph{Choice of the arcs.}
For $\varrho>b$ the equation $r^2+g(r)^2=\varrho^2$ has exactly
one root $r>b$ by strict monotonicity. Hence the circle of radius
$\varrho$ meets $M\cup\gamma$ in two arcs from the axis to $\gamma$,
each of length at most $\pi\varrho/2$. For $\varrho\le b$ only the
neck can lie on $\gamma$. By \eqref{polar} and polar integration
\cite[Theorem~3.12]{EG},
\[
 \varepsilon_j
 =\int_{D\cap\{2^j<\rho<2^{j+1}\}}|\nabla\phi|^2r^m\,dr\,dz
 =\int_{2^j}^{2^{j+1}}\int_{D\cap\{\rho=\varrho\}}
 |\nabla\phi|^2r^m\,d\ell\,d\varrho\longrightarrow0 .
\]
We choose $\rho_j\in[2^j,2^{j+1}]$ such that
\begin{equation}\label{radii}
 \int_{\Sigma_j}|\nabla\phi|^2r^m\,d\ell
 \le2^{-j}\varepsilon_j\le\frac{2\varepsilon_j}{\rho_j}.
\end{equation}
For $\rho_j\ge R_1$, let $\Sigma_j^\pm=\Sigma_j\cap\{\pm z>0\}$.
Since $S_\phi(0,z)=0$, \eqref{streamrel} and \eqref{radii} imply
\begin{equation}\label{streamarc}
 \sup_{\Sigma_j^\pm}|S_\phi|
 \le\int_{\Sigma_j^\pm}r^m|\nabla\phi|\,d\ell
 \le\left(\frac{\pi\rho_j^{m+1}}2\frac{2\varepsilon_j}{\rho_j}\right)^{1/2}
 =\sqrt{\pi\varepsilon_j}\,\rho_j^{m/2}.
\end{equation}
For $P\in\Sigma_j^\pm\setminus K$ let $P^*$ be the point on the same
arc with $|z(P^*)|=\rho_j/4$. From $P^*$ to $P$ we have
$r\ge\sqrt{15}\rho_j/4$. It follows from \eqref{streamarc} that
\[
 \begin{aligned}
 \frac{|S_\phi(P)|}{r^{m+1}}&\le C\sqrt{\varepsilon_j}\,\rho_j^{-m/2-1},\\
 |\phi(P)-\phi(P^*)|&\le C\rho_j^{-m}
 \int_{\Sigma_j^\pm}r^m|\nabla\phi|\,d\ell
 \le C\sqrt{\varepsilon_j}\,\rho_j^{-m/2}.
 \end{aligned}
\]
Together with \eqref{conebound}, this proves
\begin{equation}\label{arcbounds}
 \sup_{\Sigma_j}|\phi|\le 2C_\phi\quad\text{for large }j,\qquad
 \sup_{\Sigma_j\cap\{r>0\}}\frac{|S_\phi|}{r^{m+1}}\longrightarrow0 .
\end{equation}

By Proposition~\ref{gradient}, \eqref{gradH} and \eqref{radend},
$|\nabla u|^2\ge1/2$, $|u_z|\le1$ and $|u_r|/r\le C\rho_j^{-n}$
on $\Sigma_j$ for large $j$. Hence, by \eqref{move}, \eqref{arcbounds}
and continuity at the axis,
\[
 \sup_{\Sigma_j}\frac{|d_\phi|}{r}
 \le 2\sup_{\Sigma_j\cap\{r>0\}}
 \left|\phi\,\frac{u_r}{r}+\frac{S_\phi}{r^{m+1}}u_z\right|
 \le 4CC_\phi\rho_j^{-n}
 +2\sup_{\Sigma_j\cap\{r>0\}}\frac{|S_\phi|}{r^{m+1}}\longrightarrow0 .
\]
\end{proof}

We now apply the maximum principle to a field normalized at the origin.

\begin{proposition}\label{axial}
Let $\phi\in C^\infty(\overline\Omega)$ be an axially symmetric Jacobi
field with $\nabla\phi\in L^2(\Omega)$. Then there is $\beta\in\R$ such
that
\[
 \phi=\frac{\phi(0)}{u(0)}\,Z+\beta\,u_z\qquad\text{in }\overline\Omega .
\]
\end{proposition}

\begin{proof}
By \eqref{origin}, Lemma~\ref{symmetry} and Proposition~\ref{gradient},
\[
 f=\phi-\frac{\phi(0)}{u(0)}Z,\qquad f(0)=0,\qquad
 \nabla f\in L^2(\Omega).
\]
For this axially symmetric Jacobi field let $v=d_f/w$.
On the arcs of Lemma~\ref{arcs}, Lemmas~\ref{positive}(iii)
and~\ref{extend} imply, for large $j$,
\begin{equation}\label{vsmall}
 \frac{w}{r}\ge\frac{1}{2(m+1)},\qquad
 \mu_j:=\sup_{\Sigma_j}|v|\le2(m+1)\sup_{\Sigma_j}\frac{|d_f|}{r}
 \longrightarrow0 .
\end{equation}

For $\rho_j>\rho_0$ as in Lemma~\ref{barrier}, set
\[
 \widehat\Omega_j=\widehat\Omega\cap B_{\rho_j}(0),\qquad
 \widehat\Sigma_j=\{(\tilde y,z):(|\tilde y|,z)\in\Sigma_j\}.
\]
By \eqref{segment} every point of $\widehat\Omega_j$ can be joined
horizontally to the connected set
$(B_{\rho_j}(0)\cap\{|\tilde y|<b\})\setminus\{0\}$ within
$\widehat\Omega_j$. By Lemma~\ref{barrier},
\[
 \sup_{\widehat\Omega_j}|\hat v|
 =\max_{\overline{\widehat\Omega_j}\setminus B_{\rho_0}(0)}|\hat v| .
\]
If the maximum exceeds $\mu_j$, changing the sign of $f$ if necessary,
we have $\hat v(P)>\mu_j$ at a maximum point $P\notin\widehat\Sigma_j$.
For $P\in\widehat\Omega_j$, the strong maximum principle
\cite[Theorem~3.5]{GT} applied to \eqref{liftedeq} implies
$\hat v\equiv\hat v(P)>\mu_j$, contradicting \eqref{vsmall} by
continuity. For $P\in\widehat\Gamma$ this is a positive maximum on
$\gamma$, excluded by Lemma~\ref{oblique}(ii). Hence
\[
 \sup_{\widehat\Omega_j}|\hat v|\le\mu_j\longrightarrow0,\qquad
 d_f=0\quad\text{in }D .
\]

By Lemma~\ref{variation}(i), $f=-e_f u_z$ and $S_f=r^m e_f u_r$.
With these substitutions and \eqref{axlap}, \eqref{streamrel} becomes
\[
 \begin{pmatrix}0\\0\end{pmatrix}
 =\begin{pmatrix}r^{-m}\partial_zS_f+f_r\\r^{-m}\partial_rS_f-f_z\end{pmatrix}
 =\begin{pmatrix}-u_z&u_r\\ u_r&u_z\end{pmatrix}\nabla e_f .
\]
Since the determinant is $-|\nabla u|^2<0$ and $D$ is connected,
$e_f=-\beta$ for some $\beta\in\R$. Thus $f=\beta u_z$ throughout
$\overline\Omega$ by axial symmetry and continuity.
\end{proof}

%======================================================================
\section{The Jacobi fields of finite energy}\label{proof}
%======================================================================

Proposition~\ref{axial} determines the spherical average of a
Jacobi field of finite energy. We show that only the first spherical
harmonics can occur in the difference between the field and its
average. We then use the traces on the two ends to determine the
kernel, first under \eqref{decay} and then in the completion $\Kc$.

The horizontal translations have the common radial factor $-u_r$.
Its positivity allows us to treat all the angular modes of positive
degree by a single integral identity.

\begin{proposition}\label{modes}
Let $\phi\in C^\infty(\overline\Omega)$ be a Jacobi field of finite
Dirichlet energy. Its spherical average
\[
 \phi_0(y,z)=\frac{1}{|\Sph^m|}\int_{\Sph^m}\phi(|y|\omega,z)\,d\sigma(\omega)
\]
is a smooth axially symmetric Jacobi field of finite Dirichlet energy.
For some $c_1,\ldots,c_{n-1}\in\R$,
\[
 \phi=\phi_0+\sum_{i=1}^{n-1}c_i\,u_{y_i}\qquad\text{in }\overline\Omega .
\]
\end{proposition}

\begin{proof}
\emph{Spherical harmonics.}
For $\Theta\in SO(n-1)$, the rotation
$\widetilde\Theta(y,z)=(\Theta y,z)$ preserves \eqref{jacobi}.
Averaging over normalized Haar measure and applying Jensen's
inequality, we obtain a smooth Jacobi field with
\[
 \phi_0(X)=\int_{SO(n-1)}\phi(\widetilde\Theta X)\,d\Theta,\qquad
 \|\nabla\phi_0\|_{L^2(\Omega)}\le\|\nabla\phi\|_{L^2(\Omega)} .
\]
By \cite[Theorem~5.12]{ABR} we may choose a real orthonormal basis
of spherical harmonics $Y_{\ell,k}$ in $L^2(\Sph^m)$. Since
$\Delta_y(r^\ell Y_{\ell,k})=0$, we have
\[
 -\Delta_{\Sph^m}Y_{\ell,k}=\lambda_\ell Y_{\ell,k},\qquad
 \lambda_\ell=\ell(\ell+m-1).
\]
For $\ell\ge0$ and $(r,z)\in D\cup\gamma$, let
\[
 p_{\ell,k}(r,z)=\int_{\Sph^m}\phi(r\omega,z)\,Y_{\ell,k}(\omega)\,d\sigma(\omega).
\]
Since $\nu=(\nu_r(r,z)\omega,\nu_z(r,z))$ and $H=H(r,z)$, projection
of \eqref{jacobi} onto $Y_{\ell,k}$ and integration by parts on
$\Sph^m$ imply, for $p=p_{\ell,k}$,
\begin{equation}\label{modeeq}
 \nabla\cdot(r^m\nabla p)=\lambda_\ell r^{m-2}p\quad\text{in }D,\qquad
 \partial_\nu p=H p\quad\text{on }\gamma .
\end{equation}
Using \eqref{polar} and Parseval's identity, we obtain
\begin{equation}\label{angenergy}
 \sum_{\ell,k}\int_D\Bigl(|\nabla p_{\ell,k}|^2
 +\lambda_\ell\frac{p_{\ell,k}^2}{r^2}\Bigr)r^m\,dr\,dz
 =\int_\Omega|\nabla\phi|^2\,dX<\infty .
\end{equation}

\emph{An identity for the quotient.}
Let $h=-u_r>0$ in $D$. Since $u_{y_1}=-h\,\omega_1$ is a Jacobi
field by \eqref{uyi} and $\lambda_1=m$, we have
\begin{equation}\label{heq}
 \nabla\cdot(r^m\nabla h)=m r^{m-2}h\quad\text{in }D,\qquad
 \partial_\nu h=H h\quad\text{on }\gamma .
\end{equation}
By \cite[Remarks~1.4 and~1.5]{FFS} and the normal at the neck,
\[
 h(r,\pm g(r))=\frac{g'(r)}{\sqrt{1+g'(r)^2}}>0
 \quad\text{for }r>b,\qquad h(b,0)=1 .
\]
Testing \eqref{modeeq} and \eqref{heq} against
$\zeta\in C_c^1(D\cup\gamma)$ and integrating by parts, we obtain
\begin{align}
 \int_D\Bigl(\nabla p\cdot\nabla\zeta+\lambda_\ell\frac{p\zeta}{r^2}\Bigr)
 r^m\,dr\,dz&=\int_\gamma H p\zeta r^m\,d\ell, \label{weakb}\\
 \int_D\Bigl(\nabla h\cdot\nabla\zeta+m\frac{h\zeta}{r^2}\Bigr)
 r^m\,dr\,dz&=\int_\gamma H h\zeta r^m\,d\ell. \label{weakh}
\end{align}
For $\eta\in C_c^\infty((0,\infty)\times\R)$, we test
\eqref{weakb} with $\eta^2p$ and \eqref{weakh} with $(\eta p)^2/h$,
using $h>0$ on $D\cup\gamma$. The boundary terms cancel. Since
\[
 \nabla p\cdot\nabla(\eta^2p)
 -\nabla h\cdot\nabla\frac{(\eta p)^2}{h}
 =h^2\Bigl|\nabla\frac{\eta p}{h}\Bigr|^2-p^2|\nabla\eta|^2 ,
\]
we obtain by subtraction
\begin{equation}\label{picone}
 \int_D h^2\Bigl|\nabla\frac{\eta p}{h}\Bigr|^2r^m\,dr\,dz
 +(\lambda_\ell-m)\int_D\eta^2p^2r^{m-2}\,dr\,dz
 =\int_D p^2|\nabla\eta|^2r^m\,dr\,dz .
\end{equation}

\emph{Removal of the cutoffs.}
Let $\ell\ge1$. By \eqref{angenergy}, $p^2r^{m-2}\in L^1(D)$.
We take $\chi\in C^\infty(\R)$ with $0\le\chi\le1$, $\chi=0$ on
$(-\infty,1]$ and $\chi=1$ on $[2,\infty)$. For $0<\varepsilon<1<T$ let
\[
 \eta(r,z)=\chi\Bigl(\frac{r}{\varepsilon}\Bigr)
 \Bigl(1-\chi\Bigl(\frac{|(r,z)|}{T}\Bigr)\Bigr).
\]
Since $\operatorname{supp}\chi'\subset[1,2]$, we have
$r|\nabla\eta|\le4\|\chi'\|_\infty$. Thus, as
$\varepsilon\downarrow0$ and then $T\to\infty$,
\[
 \int_D p^2|\nabla\eta|^2r^m\,dr\,dz
 \le16\|\chi'\|_\infty^2
 \int_{D\cap(\{r\le2\varepsilon\}\cup\{|(r,z)|\ge T\})}
 p^2r^{m-2}\,dr\,dz\longrightarrow0 .
\]
For each compact $K\subset D$, eventually $\eta=1$ on $K$.
Since $\lambda_\ell\ge m$, \eqref{picone} implies
\[
 \int_K h^2\Bigl|\nabla\frac{p}{h}\Bigr|^2r^m\,dr\,dz
 +(\ell-1)(\ell+m)\int_K p^2r^{m-2}\,dr\,dz=0 .
\]
As $K$ is arbitrary and $D$ is connected, we conclude that
\[
 p_{\ell,k}=0\quad\text{for }\ell\ge2,\qquad p_{1,k}/h=\mathrm{const}.
\]
The space of first harmonics is $\{\omega\mapsto c\cdot\omega:c\in\R^{n-1}\}$.
Thus for some $c\in\R^{n-1}$, \eqref{uyi} implies
\[
 \phi(r\omega,z)=\phi_0(r,z)-h(r,z)\sum_{i=1}^{n-1}c_i\omega_i
               =\phi_0(r,z)+\sum_{i=1}^{n-1}c_i u_{y_i}(r\omega,z)
\]
in $L^2(\Sph^m)$, hence pointwise on $\overline\Omega$ by continuity.
\end{proof}

On $\Gamma$ we have $Z=X\cdot\nu$ and $u_z=-\nu\cdot e_z$.
The computation of $X\cdot\nu$ in
\cite[proof of Corollary~1.4 and Remark~1.5]{BKper} applies in
every dimension considered here by \eqref{enddata}.

\begin{lemma}\label{limits}
On the sheets $(r\omega,\pm g(r))\in\Gamma_\pm$, $r>b$, the
following limits hold as $r\to\infty$:
\begin{equation}\label{traces}
 Z=\frac{rg'(r)-g(r)}{\sqrt{1+g'(r)^2}}\longrightarrow-a,\qquad
 u_z=\frac{\pm1}{\sqrt{1+g'(r)^2}}\longrightarrow\pm1 .
\end{equation}
\end{lemma}

The horizontal translations have zero limit on both sheets.

\begin{lemma}\label{horiz}
The functions $u_{y_1},\ldots,u_{y_{n-1}}$ are linearly independent
Jacobi fields in $\Kc_0$.
\end{lemma}

\begin{proof}
By Lemma~\ref{symmetry} and Proposition~\ref{gradient}, the Jacobi
fields $u_{y_i}$ satisfy, for large $|X|$,
\[
 |u_{y_i}(X)|+|X|\,|\nabla u_{y_i}(X)|\le C|X|^{1-n}.
\]
Hence $u_{y_i}\in\Kc_0$. By \eqref{uyi} and $u_r<0$ in $D$,
\[
 \sum_i c_iu_{y_i}=0\quad\Longrightarrow\quad
 c\cdot\omega=0\ \text{for all }\omega\in\Sph^m
 \quad\Longrightarrow\quad c=0 .
\]
\end{proof}

\begin{proof}[Proof of Theorem~\ref{main}\textup{(i) and (ii)}]
By Propositions~\ref{modes} and~\ref{axial}, each smooth Jacobi
field of finite energy satisfies
\[
 \phi=\sum_{i=1}^{n-1}c_i u_{y_i}+cZ+\beta u_z .
\]
This proves~(i). By Lemma~\ref{horiz} and \eqref{traces},
uniformly in $\omega$,
\[
 \phi(r\omega,\pm g(r))=-ac\pm\beta+o(1)\qquad\text{as }r\to\infty .
\]
Since $a>0$, \eqref{decay} holds precisely when $c=\beta=0$.
Lemma~\ref{horiz} now proves~(ii).
\end{proof}

The Dirichlet norm alone controls differences of averages. To estimate
an average itself we use \eqref{decay} at infinity and sum the
differences over successive dyadic scales. The resulting estimates
extend to $\Kc$.

By \eqref{enddata} we can choose $L_0\ge4b$ such that
\begin{equation}\label{L0}
 g(r)\le\frac{r}{100}\quad\text{and}\quad g'(r)\le\frac14
 \qquad\text{for }r\ge\frac{L_0}{2}.
\end{equation}
For a measurable set $E$ of finite positive volume let
$v_E=|E|^{-1}\int_Ev\,dX$. For $L\ge L_0$ we compare the averages
on balls centered on the axis with those on the portions
\[
 P_L^\pm=\Bigl\{(y,\pm g(|y|)):\ |y-Le_1|<\frac{L}{8}\Bigr\}
\]
of the free boundary. More precisely, we set
\[
 A_L^\pm(v)=v_{B_{L/16}((0,\pm L))},\qquad
 T_L^\pm(v)=\frac{1}{\sigma(P_L^\pm)}\int_{P_L^\pm}v\,d\sigma .
\]

\begin{lemma}\label{means}
Let $v\in H^1(\Omega\cap B_\rho(0))$ for every $\rho>0$ and
$\nabla v\in L^2(\Omega)$. There is a constant $C$ independent of
$v$ and $L\ge L_0$ such that
\[
 |A_{2L}^\pm(v)-A_L^\pm(v)|+|T_L^\pm(v)-A_L^\pm(v)|
 \le C L^{1-\frac{n}{2}}\|\nabla v\|_{L^2(\Omega)} .
\]
\end{lemma}

\begin{proof}
By reflection we may take the upper sign. For a ball $B$ of radius
$\rho$ and $E\subset B$ with $|E|\ge\theta|B|>0$, the Cauchy and
Poincar\'e inequalities \cite[(7.45)]{GT} imply
\begin{equation}\label{poincare}
 |v_E-v_B|\le |E|^{-1/2}\|v-v_B\|_{L^2(B)}
 \le C(n,\theta)\rho^{1-\frac{n}{2}}\|\nabla v\|_{L^2(B)} .
\end{equation}
Let $B=B_{5L/4}((0,3L/2))$. By \eqref{L0} and monotonicity of $g$,
\[
 B_{L/16}((0,L))\cup B_{L/8}((0,2L))\subset B
 \subset\{|y|<5L/4,\ z>L/4>g(5L/4)\}\subset\Omega .
\]
Applying \eqref{poincare} with $\theta=20^{-n}$, we obtain
\[
 |A_{2L}^+(v)-v_B|+|A_L^+(v)-v_B|
 \le C L^{1-\frac{n}{2}}\|\nabla v\|_{L^2(B)} .
\]

Let $F_*=\{|y-e_1|<1/8\}$ and $U_*=F_*\times(0,1)$. The map
$\Psi_L(y,z)=(Ly,Lz+g(L|y|))$ satisfies
\[
 \Psi_L(U_*)\subset\Omega,\qquad \Psi_L(F_*\times\{0\})=P_L^+ .
\]
By \eqref{L0}, since $7L/8<L|y|<9L/8$,
\[
 \det D\Psi_L=L^n,\qquad |D\Psi_L|\le5L/4,\qquad
 0\le g(L|y|)\le9L/800<L/64 .
\]
Changing variables, we deduce for $\tilde v=v\circ\Psi_L$ that
\begin{equation}\label{rescale}
 \|\nabla\tilde v\|_{L^2(U_*)}
 \le \tfrac54 L^{1-\frac{n}{2}}\|\nabla v\|_{L^2(\Psi_L(U_*))}.
\end{equation}
Let $B_*=B_{1/64}((e_1,7/8))\subset U_*$. On $F_*$ we have
$1\le\sqrt{1+g'(L|y|)^2}\le5/4$. By the surface area formula,
the trace theorem \cite[Theorem~3.38]{McL} and the Poincar\'e inequality
on $U_*$ with average over $B_*$ as in \eqref{poincare},
we obtain
\[
 |T_L^+(v)-\tilde v_{B_*}|
 \le \frac{5}{4|F_*|}\int_{F_*}|\tilde v(y,0)-\tilde v_{B_*}|\,dy
 \le C\|\nabla\tilde v\|_{L^2(U_*)}.
\]
Since $\det D\Psi_L=L^n$ and $g(L|y|)<L/64$, the set $E=\Psi_L(B_*)$
satisfies
\[
 \tilde v_{B_*}=v_E,\qquad |E|=L^n|B_*|,\qquad
 E\subset B_{L/32}((Le_1,7L/8))\subset B .
\]
Here $\sqrt{1+(5/8)^2}+1/32<5/4$. By \eqref{rescale} and \eqref{poincare},
\[
 |T_L^+(v)-v_B|\le C\|\nabla\tilde v\|_{L^2(U_*)}+|v_E-v_B|
 \le C L^{1-\frac{n}{2}}\|\nabla v\|_{L^2(\Omega)} .
\]
\end{proof}

Recall that $\widetilde\Theta(y,z)=(\Theta y,z)$ for $\Theta\in SO(n-1)$.

\begin{lemma}\label{complete}
\leavevmode
\begin{enumerate}
\item[(i)] For some $C>0$, all $v\in\Kc_0$ and $L\ge L_0$ satisfy
 \begin{equation}\label{meanbound}
  |A_L^\pm(v)|+|T_L^\pm(v)|\le C L^{1-\frac{n}{2}}\|\nabla v\|_{L^2(\Omega)} .
 \end{equation}
\item[(ii)] Every Cauchy sequence $(v_k)$ in $\Kc_0$ converges to a
 function $v$ in $H^1(\Omega\cap B_\rho(0))$ for every $\rho>0$, with
 $\nabla v_k\to\nabla v$ in $L^2(\Omega)$. The map $[v_k]\mapsto v$
 is a well-defined linear isometry for the Dirichlet norm, and $v$
 satisfies \eqref{meanbound}.
\item[(iii)] For each $\Theta\in SO(n-1)$ the map
 $v\mapsto v\circ\widetilde\Theta$ is an isometry of $\Kc$.
\end{enumerate}
\end{lemma}

\begin{proof}
(i) Since $|y|\ge7L/8$ on $P_L^\pm$, \eqref{decay} and
Lemma~\ref{means} imply $T_L^\pm(v),A_L^\pm(v)\to0$ for $v\in\Kc_0$.
Summing over dyadic scales, we find for $n\ge3$
\[
 |A_L^\pm(v)|\le\sum_{j=0}^\infty|A_{2^{j+1}L}^\pm(v)-A_{2^jL}^\pm(v)|
 \le\frac{C L^{1-\frac{n}{2}}}{1-2^{1-\frac{n}{2}}}\|\nabla v\|_{L^2(\Omega)} .
\]
Another application of Lemma~\ref{means} proves \eqref{meanbound}.

(ii) By Sard's theorem, $\partial B_\rho(0)$ meets $\Gamma$
transversally for almost every $\rho\ge2L_0$. Then
$U_\rho=\Omega\cap B_\rho(0)$ is bounded, Lipschitz and connected
by \eqref{segment}, with $B_{L_0/16}((0,L_0))\subset U_\rho$.
Compactness of $H^1(U_\rho)\hookrightarrow L^2(U_\rho)$
\cite[Theorem~7.26]{GT} implies
\[
 \|v-A_{L_0}^+(v)\|_{L^2(U_\rho)}
 \le C_\rho\|\nabla v\|_{L^2(U_\rho)} .
\]
Otherwise, by normalization and compactness, a subsequence satisfies
\[
 A_{L_0}^+(v_j)=0,\qquad \|v_j\|_{L^2(U_\rho)}=1,\qquad
 \nabla v_j\to0,\qquad v_j\to c\quad\text{in }L^2(U_\rho)
\]
for a constant $c$, which would imply both $c=0$ and $\|c\|_{L^2(U_\rho)}=1$.
Together with~(i) this implies
\[
 \|v_k-v_l\|_{H^1(U_\rho)}
 \le C_\rho\bigl(|A_{L_0}^+(v_k-v_l)|+\|\nabla(v_k-v_l)\|_{L^2(\Omega)}\bigr)
 \le C_\rho'\|\nabla(v_k-v_l)\|_{L^2(\Omega)} .
\]
Along such radii $\rho\to\infty$, local limits agree on overlaps
and equivalent sequences have the same limit. The global limit of
$\nabla v_k$ coincides locally with $\nabla v$. Thus the linear map
$[v_k]\mapsto v$ satisfies
\[
 v_k\to v\ \text{in }H^1(U_\rho),\qquad
 \nabla v_k\to\nabla v\ \text{in }L^2(\Omega).
\]
For $\rho>2L$ we have $P_L^\pm\subset\Gamma\cap B_{2L}(0)$.
By \cite[Theorem~3.38]{McL}, both averages are continuous on
$H^1(U_\rho)$, so \eqref{meanbound} passes to the limit.

(iii) Since $\widetilde\Theta$ preserves $\Omega$, $\Gamma_\pm$,
$U_\rho$ and \eqref{decay}, we have $v_k\circ\widetilde\Theta\in\Kc_0$ and
\[
 \|\nabla(v_k\circ\widetilde\Theta)\|_{L^2(\Omega)}
 =\|\nabla v_k\|_{L^2(\Omega)},\qquad
 v_k\circ\widetilde\Theta\to v\circ\widetilde\Theta\ \text{in }H^1(U_\rho).
\]
\end{proof}

\begin{proof}[Proof of Theorem~\ref{main}\textup{(iii)}]
Lemma~\ref{horiz} and integration by parts show that each
$u_{y_i}\in\Kc$ satisfies \eqref{weakjac}. Conversely, for a weak
Jacobi field $v\in\Kc$, Lemma~\ref{complete}(ii), Remark~\ref{weak}
and part~(i) imply
\[
 v=\sum_{i=1}^{n-1}c_i u_{y_i}+cZ+\beta u_z .
\]
Since $|y|\ge7L/8$ on $P_L^\pm$, \eqref{meanbound} and the uniform
limits in Lemmas~\ref{limits} and~\ref{horiz} imply
\[
 0=\lim_{L\to\infty}T_L^\pm(v)=-ac\pm\beta
 \quad\Longrightarrow\quad c=\beta=0 ,
\]
as $a>0$.
\end{proof}

\begin{proof}[Proof of Corollary~\ref{axvanish}]
By axial symmetry, Theorem~\ref{main}(ii) and \eqref{uyi},
\[
 \phi(-r\omega,z)=\phi(r\omega,z)=u_r(r,z)\sum_{i=1}^{n-1} c_i\omega_i
 =-\phi(-r\omega,z)\qquad\text{for }(r,z)\in D .
\]
Hence $\phi\equiv0$ by continuity.
\end{proof}

%======================================================================
\section{Uniqueness and classification}\label{globproof}
%======================================================================

For an axially symmetric solution, the potential and the stream
function map the upper half of the meridian domain onto a fixed
quadrant. We compare two solutions there by varying the radius at
fixed potential. We then show that two unbounded components at
infinity suffice to apply the symmetry theorem of
Fern\'andez-Real--Florit-Simon--Serra~\cite[Remark~1.3]{FFS}.
In Subsection~\ref{prescribed} we derive local uniqueness from
Theorem~\ref{main}.

\subsection{Uniqueness under axial symmetry}

Consider classical entire solutions $v=v(r,|z|)$. We allow the neck
radius $b>0$ and the function $g\in C([b,\infty))$ to depend on $v$.
We assume that $g(b)=0$, that $g$ is smooth and strictly increasing
for $r>b$, and that
\begin{equation}\label{shape}
 \{v=0\}=\{r\ge b,\ |z|\le g(r)\},\qquad
 v_r<0\ \text{in }\Omega_v\cap\{r>0\},\qquad
 v_z>0\ \text{in }\Omega_v\cap\{z>0\}.
\end{equation}
The behaviour of $g$ at infinity is left free. The solution in
Proposition~\ref{LWW} satisfies these conditions.

\begin{proposition}\label{radiiorder}
Let $v_1,v_2$ be as in \eqref{shape}, with $c_i=v_i(0,0)$. Then
\[
 v_2(X)=\rho v_1(X/\rho),\qquad \rho=c_2/c_1 .
\]
Either the value at the origin or the neck radius determines the
solution uniquely.
\end{proposition}

\begin{proof}
\emph{Behaviour at infinity.}
For either solution $v$, the bounds in \cite[Lemmas~3.2 and~3.12]{CFFS} imply
$|\nabla v|\le1$ and $H_v\ge0$. Since $g'\ge0$, on the upper sheet
\[
 \left(\frac{r^m g'}{\sqrt{1+(g')^2}}\right)'=-r^mH_v\le0
 \quad\Longrightarrow\quad
 g'=O(r^{-m}),\qquad v_z=\frac1{\sqrt{1+(g')^2}}\longrightarrow1 .
\]
For each $\epsilon>0$, choose $B>b$ so that $1-v_z\le\epsilon$
on $\Gamma_v\cap\{z>0,\,|X|>B\}$. In
$\Omega_v\cap\{|X|>B,\,0<z<L\}$ the maximum principle implies
\[
 0\le1-v_z\le\epsilon+2(B/|X|)^m+2z/L+
 \delta\bigl(|y|^2+(n-1)(L^2-z^2)\bigr)
 \quad\text{for }\delta>0 .
\]
Indeed, the harmonic majorant is at least $2$ on $|X|=B$ and $z=L$,
and tends uniformly to infinity as $|y|\to\infty$. By \eqref{shape}
the domain stays away from $z=0$. Letting $\delta\downarrow0$ and
then $L\to\infty$, we obtain
\[
 \limsup_{\substack{|X|\to\infty\\ X\in\overline{\Omega_v},\ z>0}}
 (1-v_z)\le\epsilon .
\]

\smallskip\noindent\emph{Coordinates on the quadrant.}
On the closed upper meridian of $\overline{\Omega_v}$ we set
\[
 t=v(r,z),\qquad s=\int_0^r x^m v_z(x,z)\,dx,\qquad
 \sigma=((m+1)s)^{1/(m+1)} .
\]
As in Lemma~\ref{streamfn}, by \eqref{shape},
$(s_r,s_z)=r^m(v_z,-v_r)$. Since $v_z>0$ in the upper phase and
$v_z\to1$ at infinity, each level is a graph over $r\ge r_0$.
With $c=v(0,0)$, \eqref{shape} and the Bernoulli condition imply
\[
 \begin{gathered}
 r_0=b\ \text{if }t=0,\qquad v(r_0,0)=t\ \text{if }0<t<c,
 \qquad r_0=0\ \text{if }t\ge c,\\
 \frac{ds}{dr}=
 \begin{cases}
 r^m\sqrt{1+(g')^2},&t=0,\\
 r^m|\nabla v|^2/v_z,&t>0
 \end{cases}
 \quad\text{for }r>r_0.
 \end{gathered}
\]
Thus $s$ increases strictly from zero. For $r>0$,
\begin{equation}\label{avgstream}
 (\sigma/r)^{m+1}=(m+1)\int_0^1 x^m v_z(xr,z)\,dx\le1 .
\end{equation}
For $0<\eta<1$ we have $|(xr,z)|\ge\eta|(r,z)|$ on $[\eta,1]$.
Hence
\[
 0\le1-(\sigma/r)^{m+1}
 \le\eta^{m+1}+\sup_{\eta\le x\le1}(1-v_z(xr,z))
 =\eta^{m+1}+o(1)\quad\text{as }|(r,z)|\to\infty .
\]
Letting $\eta\downarrow0$, we deduce $\sigma/r\to1$ uniformly.
Thus $s\to\infty$ along every level. Since $v(r,z)\to\infty$
uniformly for bounded $r$ as $z\to\infty$, the map $(r,z)\mapsto(t,s)$
is a proper continuous bijection onto $[0,\infty)^2$. Its continuous
inverse $(\rad,\hei)$ satisfies $\rad/\sigma\to1$ uniformly as
$t+s\to\infty$, $s>0$.

By \eqref{inverse}, \eqref{nonlinear} and the Bernoulli condition,
\[
 \begin{gathered}
 \hei_t=\rad^m\rad_s,\qquad \hei_s=-\rad^{-m}\rad_t,\qquad
 (\rad^{-m}\rad_t)_t+(\rad^m\rad_s)_s=0 ,\\
 \rad_t=v_r/|\nabla v|^2\le0,\qquad
 \rad_s=v_z/(\rad^m|\nabla v|^2)\ge0 .
 \end{gathered}
\]
\begin{equation}\label{speed}
 \rad_t^2+\rad^{2m}\rad_s^2=1\qquad\text{on }t=0 .
\end{equation}
Here $\rad(t,0)>0$ precisely for $t<c$. There $v$ is even and $s$
odd in $z$, with Jacobian $-r^m|\nabla v|^2\ne0$, including the neck
where $v_r=-1$. Hence $\rad$ extends smoothly and evenly in $s$.

\smallskip\noindent\emph{The axis.}
For $t>c$, \eqref{avgstream} and $v_z(0,\hei(t,0))>0$ imply that
$\sigma/r$ is smooth, positive and even in $r$ near the axis.
Thus $(v,\sigma)$ are local coordinates for signed $r$, and
$A=\rad/\sigma$ extends smoothly, positively and evenly in $\sigma$.
With $\partial_s=\sigma^{-m}\partial_\sigma$ and
$\sigma=|Y|$, $Y\in\R^{m+3}$, \eqref{nonlinear} becomes
\[
 -(A^{-m}A_t)_t=(A^m A_\sigma)_\sigma+
 \frac{m+2}{\sigma} A^m A_\sigma=\divg_Y(A^m\nabla_Y A)
\]
also at $Y=0$ by continuity. Since $v_z(0,0)=0$, \eqref{avgstream}
and continuity of the inverse imply
\[
 (t,s)\to(c,0),\quad s>0\quad\Longrightarrow\quad
 (\rad,\hei)\to(0,0),\qquad \rad/\sigma\to\infty .
\]

\smallskip\noindent\emph{Ordering the radii.}
For $c_1<c_2$ and $\lambda>1$, let
$P_\lambda(t,s)=\lambda\rad_2(t,s/\lambda^m)$ as in
Remark~\ref{scaling}. Each term in \eqref{nonlinear} for the radius
acquires the factor $\lambda^{1-m}$. By \eqref{speed} and
\eqref{avgstream}, locally uniformly in $\lambda$,
\[
 \begin{gathered}
 (P_\lambda)_t^2+P_\lambda^{2m}(P_\lambda)_s^2=\lambda^2
 \quad\text{on }t=0,\\
 P_\lambda/\sigma\ge\lambda^{1/(m+1)},\qquad
 P_\lambda/\sigma\to\lambda^{1/(m+1)}
 \quad\text{as }t+s\to\infty,\quad s>0 .
 \end{gathered}
\]
For $c_1<T<c_2$, regularity at the axis, the limit at infinity and
monotonicity imply
\[
 \sup_{\{t\ge T\}\cup\{s\ge1\}}\frac{\rad_1}{\sigma}<\infty,
 \qquad
 \inf_{[0,T]\times[0,1]}P_\lambda
 \ge\lambda\rad_2(T,0)\to\infty\quad\text{as }\lambda\to\infty .
\]
Thus $\{\lambda>1:P_\lambda\ge\rad_1\}$ is nonempty and relatively
closed by continuity.

Fix $\lambda$ in this set. Where both radii are positive, the
difference $P_\lambda-\rad_1\ge0$ satisfies a locally uniformly
elliptic equation with locally bounded coefficients, obtained by
integrating the linearization along the segment between the two radii.
Replacing the coefficient of order zero by its nonpositive part
leaves a supersolution. Since the limiting quotients differ, the
strong minimum principle and reflection imply strict inequality for
$t,s>0$ and on $s=0$, $0<t<c_1$. For $c_1\le t<c_2$,
$\rad_1(t,0)=0<P_\lambda(t,0)$. On $t=0$ contact would imply
\[
 (P_\lambda)_s=(\rad_1)_s,\quad
 (\rad_1)_t\le(P_\lambda)_t\le0
 \quad\Longrightarrow\quad
 \lambda^2\le1
\]
by \eqref{speed}, also at the corner by evenness in $s$.

If openness failed at $\lambda$, continuity would allow
\[
 \lambda_j\to\lambda,\qquad s_j>0,\qquad
 P_{\lambda_j}(t_j,s_j)<\rad_1(t_j,s_j).
\]
The uniform limits at infinity bound $t_j+s_j$. By strict inequality
elsewhere, along a subsequence $(t_j,s_j)\to(t,0)$ with $t\ge c_2$.
For $t=c_2>c_1$ the axis limits contradict the inequality since,
with $\sigma_j=((m+1)s_j)^{1/(m+1)}$,
\[
 P_{\lambda_j}(t_j,s_j)/\sigma_j\to\infty,\qquad
 \rad_1(t_j,s_j)/\sigma_j=O(1).
\]
For $t>c_2$ both quotients solve the equation for $A$ and touch
at $Y=0$ by joint continuity. The strong minimum principle as above
would imply equality off the axis. This proves openness, whence
\[
 \rad_1\le P_\lambda\quad\text{for all }\lambda>1,\qquad
 \rad_1\le\lim_{\lambda\downarrow1}P_\lambda=\rad_2 .
\]

For $c_1=c_2$ the Bernoulli dilation $\rho v_2(X/\rho)$ with
$\rho>1$ has central value $\rho c_2>c_1$. Thus
\[
 \rad_1(t,s)\le \rho\rad_2(t/\rho,s/\rho^{m+1})
 \longrightarrow\rad_2(t,s)\qquad\text{as }\rho\downarrow1 .
\]
Interchanging the solutions proves $\rad_1=\rad_2$. By
\eqref{inverse}, $\hei_1-\hei_2$ is constant and vanishes on $s=0$,
$0<t<c_1$. Inversion and reflection imply $v_1=v_2$. For arbitrary
$c_1,c_2$ we first dilate $v_1$ by $c_2/c_1$.
\end{proof}

\subsection{Two unbounded components}

\begin{proof}[Proof of Theorem~\ref{global}]
Let $B_l=B_l(0)$ and let $D_1$ be one unbounded component of
$\Omega_v\setminus\overline{B_{R_0}}$. In the exterior region set
\[
 w_1=v\mathbf 1_{D_1},\qquad w_2=v-w_1,\qquad D_2=\{w_2>0\}.
\]
Local connectedness of the positive side near smooth boundary points
ensures that both $w_i$ are classical solutions there. By
\cite[Lemma~3.2]{CFFS} applied to $v$ and integration by parts,
\[
 |\nabla w_i|\le1,\qquad \Delta w_i=\mathcal H^{n-1}\lfloor\partial D_i .
\]

\smallskip\noindent\emph{Nontriviality of the limits.}
Each $D_i$ has an unbounded component. For large $R$ choose
$p_i\in D_i\cap\partial B_{3R/2}$. Since
$B_{R/4}(p_i)\subset A_R:=B_{2R}\setminus\overline{B_R}$,
\cite[Lemma~3.5 and Remark~3.6]{CFFS}, disjointness and relative
isoperimetry imply
\[
 \begin{gathered}
 |D_i\cap A_R|\ge |D_i\cap B_{R/4}(p_i)|\ge c_nR^n,\qquad
 |A_R\setminus D_i|\ge c_nR^n,\\
 \mathcal H^{n-1}(\partial D_i\cap A_R)\ge c_nR^{n-1}.
 \end{gathered}
\]
By the gradient bound, every sequence $R\to\infty$ has a subsequence
with
\[
 0\le\frac{w_i(RX)}R\le\frac{v(0)}R+|X|,\qquad
 \frac{w_i(R\,\cdot)}R\to W_i
 \quad\text{in }C^0_{\rm loc}(\R^n\setminus\{0\}).
\]
For $0\le\eta\in C_c^\infty(\R^n\setminus\{0\})$ equal to one on
$1\le|X|\le2$, the area bound implies
\[
 \int_{\R^n}W_i\Delta\eta\,dX
 =\lim_{R\to\infty}R^{1-n}\int_{\partial D_i}\eta(X/R)\,d\mathcal H^{n-1}(X)
 \ge c_n .
\]
Hence $W_i\not\equiv0$. The limits extend by zero as Lipschitz
functions, with $W_1W_2=0$ and $\Delta W_i=0$ in $\{W_i>0\}$.

\smallskip\noindent\emph{The two limiting slopes.}
For $q\in\Gamma_v$, $|v(q+RX)-v(RX)|/R\le|q|/R$. Thus $W_1+W_2$
is a blowdown of the stationary solution $v$ centered at $q$.
By Weiss~\cite[Theorem~3.1]{Weiss} and
\cite[formulas~(4.5) and~(4.6) and the paragraph following them]{CFFS},
this sum is homogeneous of degree one. Each positive ray lies in
one positivity set by continuity. Hence $W_i(\lambda X)=\lambda W_i(X)$
for $\lambda>0$. Since the degrees sum to two, the equality case in
Beck--Jerison~\cite[Theorem~1.1]{BJ} implies
\[
 W_1=\alpha_1(e\cdot X)_+,\qquad W_2=\alpha_2(-e\cdot X)_+,
 \qquad |e|=1,\quad\alpha_i>0 .
\]
On a ball centered at $p\in e^\perp$ of radius $0<r<|p|$,
the rescaled solutions are uniformly Lipschitz for large $R$ and
$\partial^*\{W_i>0\}=e^\perp$. After rescaling to unit radius,
we apply the theorem of Kriventsov--Weiss~\cite[Theorem~1.3]{KrW} to obtain
\[
 \alpha_i\mathcal H^{n-1}\lfloor e^\perp
 =\Delta W_i=\mathcal H^{n-1}\lfloor e^\perp ,
 \qquad \alpha_1=\alpha_2=1 .
\]
Since every sequence has such a subsequence,
\[
 \min_{|e|=1}\ \sup_{1/2\le |X|\le1}
 \left(\left|\frac{w_1(RX)}R-(e\cdot X)_+\right|
 +\left|\frac{w_2(RX)}R-(-e\cdot X)_+\right|\right)
 \longrightarrow0\qquad\text{as }R\to\infty .
\]
On $\{w_1(RX)>0\}$ the second summand equals $(-e\cdot X)_+$,
and conversely for $w_2$. This is asymptotic flatness as in
\cite[before Theorem~1.6]{FFS}, with $e$ depending on $R$.
Since $v=w_1+w_2$ outside a ball and depends on more than one
direction, \cite[Remark~1.3]{FFS} extends \cite[Theorem~1.2]{FFS}
to this case for $n\ge3$. The exterior of a ball has only one
unbounded component outside any ball. Hence $v$ satisfies
\eqref{shape} up to a rigid motion and dilation, and
Proposition~\ref{radiiorder} applies.
\end{proof}

\begin{proof}[Proof of Corollary~\ref{classify}]
Up to rigid motions and Bernoulli dilations, either $v=v_{\rm ball}$
or $v$ satisfies \eqref{shape}. Under the curvature hypothesis this
follows from \cite[Definition~5.1 and Theorem~5.3]{FFS}. For finite
Morse index we use \cite[Theorem~1.1]{FFS} if $n=3$ and
\cite[Corollary~3.9]{LZ} if $4\le n\le6$.
In the case of \eqref{shape}, Proposition~\ref{radiiorder} applied to
$u$ and $v$ shows that $v$ is a Bernoulli dilation of $u$.

To prove that $u$ has finite Morse index, choose $L$ large with
$\partial B_L(0)$ transverse to $\Gamma$. Set
\[
 K=\Omega\cap B_L(0),\quad E=\Omega\setminus\overline{B_L(0)},
 \quad\Sigma=\Omega\cap\partial B_L(0).
\]
By Proposition~\ref{gradient} and Lemma~\ref{symmetry},
$p=|u_z|\ge1/2$ is a Jacobi field on $E$.
For $f\in C_c^\infty(\overline\Omega)$, integration by parts with
outer normal $\nu_E$ and
$|\nabla f|^2-\nabla p\cdot\nabla(f^2/p)=p^2|\nabla(f/p)|^2\ge0$
implies
\[
 Q_u(f)\ge\int_K|\nabla f|^2\,dX
 -\int_{\Gamma\cap\partial K}H f^2\,d\sigma
 +\int_\Sigma\frac{\partial_{\nu_E}p}{p} f^2\,d\sigma .
\]
The embedding $H^1(K)\hookrightarrow L^2(K)$ and the trace map
$H^1(K)\to L^2(\partial K)$ are compact. Hence the form on the right
has finite negative index. Since restriction to $K$ is injective on
every subspace on which $Q_u$ is negative definite, $\operatorname{ind}(u)<\infty$.
\end{proof}

\subsection{Uniqueness with prescribed ends}\label{prescribed}

\begin{proof}[Proof of Corollary~\ref{fixed}]
For $L$ large and $|y|>L$,
\[
 \sigma z=P_v^\sigma(y,t)>a/2\quad(t\ge0),\qquad v(y,0)=0 .
\]
Since $n\ge3$, the two graphs at $t=1$ over $\{|y|>L\}$ are
connected, unbounded and separated by $z=0$ outside $B_L$.
Dependence on one variable implies $v=(|z|-a)_+$. Otherwise
Theorem~\ref{global} applies. The limiting planes $z=\pm a$ fix
the axial direction, the plane of symmetry and the scale. Thus
$v(y,z)=u(y-c,z)$ and, by Proposition~\ref{LWW}(c),
\[
 v(0,0)>0\ \Longrightarrow\ |c|<b,\qquad
 0<|c|<b\ \Longrightarrow\ \nabla_yv(0,0)=-u_r(|c|,0)\frac c{|c|}\ne0 .
\]
\end{proof}

We next formulate a local version and show how it follows from
nondegeneracy.
Here $\sigma\in\{+1,-1\}$
and $s=\sigma z$ denotes the signed vertical coordinate.
On either end we express the level surface $v=t$ as $s=P(y,t)$.
For $u$ the coordinates $Y=(y,t)$ cover $D_{R/2}$ for large $R$.
Indeed, on each vertical line $u$ increases strictly with $s$ in the
corresponding positive half by Proposition~\ref{LWW}(c), and tends to
infinity by Proposition~\ref{gradient}. For $|y|\ge b$ it starts
at zero, and for $|y|<b$ its value at $z=0$ is at most $u(0)$.
By implicit differentiation of $v(y,\sigma P(y,t))=t$, we have
$P_t=1/v_s$ and $\nabla_yP=-\nabla_yv/v_s$ at corresponding points.
For $u$, Proposition~\ref{gradient} therefore implies
\begin{equation}\label{heightgrad}
           \nabla P_u^\sigma(Y)\longrightarrow (0,1)
           \qquad\text{as }|Y|\to\infty .
\end{equation}

Fix $L>1$ and take $R$ large enough that both graphs of $u$ exist
over $D_{R/2}$ and satisfy the following derivative bounds strictly
there. For $v$ we require that the whole of $\mathcal S(v)$ over
$|Y|>R$ consist of two graphs $z=\sigma P_v^\sigma(Y)$, smooth up
to $t=0$, with
\begin{equation}\label{fixedends}
 |\nabla_yP_v^\sigma|\le L,\qquad L^{-1}\le (P_v^\sigma)_t\le L,
 \qquad P_v^\sigma(Y)-t-a\longrightarrow0
 \quad\text{as }|Y|\to\infty
\end{equation}
uniformly on each end. At $t=0$ the last condition fixes the two
asymptotic planes. For $t>0$ it prescribes the limiting heights of
the level sets. A dilation by $\lambda$ followed by a vertical
translation by $d$ replaces $a$ by $\lambda a+d$ on the upper graph
and by $\lambda a-d$ on the lower one. Thus \eqref{fixedends}
fixes $\lambda=1$ and $d=0$ and leaves the horizontal center free.

Let $K_s(v)=\mathcal S(v)\cap\{|Y|\le s\}$. On the bounded part
of the graph we consider a $C^{2,\alpha}$ diffeomorphism
$F:K_{3R}(u)\to K_{3R}(v)$ taking the free boundary and the cut
$|Y|=3R$ to their counterparts. We measure $F-\mathrm{id}$ in a
fixed finite atlas on $K_{3R}(u)$.

\begin{proposition}\label{local}
Let $n\ge3$, $0<\alpha<1$, and fix $R,L$ as above. There exists
$\varepsilon>0$ such that every classical entire solution $v$
satisfying \eqref{fixedends} and admitting such a map $F$
with $\|F-\mathrm{id}\|_{C^{2,\alpha}}<\varepsilon$ satisfies
\[
 v(y,z)=u(y-c,z)\qquad\text{for some }c\in\R^{n-1}.
\]
If $\nabla_y v(0,0)=0$, then $v=u$. In particular, equality holds
for solutions in this neighborhood which are axially symmetric
about the original axis.
\end{proposition}

Indeed, by considering $F(0,0,u(0,0))$ and using $|\nabla v|\le1$
from~\cite[Lemma~3.2]{CFFS}, we obtain
$v(0,0)\ge u(0,0)-C\varepsilon>0$ for small $\varepsilon$.
The proposition follows at once from Corollary~\ref{fixed}.
For the independent proof based on Theorem~\ref{main}, we first
estimate the difference of the two heights at infinity.

For $p\in\R^{n-1}$ and $q>0$ we set
\[
 G(p,q)=\frac{1+|p|^2}{2q}+\frac q2 .
\]
This is the Bernoulli energy density in the coordinates $Y$, with a
factor $1/2$, since $dy\,ds=P_t\,dy\,dt$ and
$|\nabla v|^2=(1+|\nabla_yP|^2)/P_t^2$. Differentiating
$v(y,\sigma P(y,t))=t$ and using
$DG=(p/q,\,1/2-(1+|p|^2)/(2q^2))$, we find
\[
 \divg_Y DG(\nabla P)=-(\Delta v)(y,\sigma P),\qquad
 2D_qG(\nabla P)=1-|\nabla v(y,\sigma P)|^2 .
\]
The equations for $v$ thus read
\begin{equation}\label{heightEq}
 \divg_Y DG(\nabla P)=0\quad\text{in }D_R,\qquad
 D_qG(\nabla P)=0\quad\text{on }\{t=0,\ |y|>R\}.
\end{equation}
The following estimate ensures that the largest difference between
two such heights occurs on the sphere of radius $R$.

\begin{lemma}\label{hdecay}
Let $P_1,P_2$ solve \eqref{heightEq} with the gradient bounds
in \eqref{fixedends}, and assume $d=P_1-P_2\to0$ uniformly at
infinity. Then
\[
 \|d\|_{L^\infty(D_R)}
 \le \sup_{|Y|=R,\,t\ge0}|d(Y)|,\qquad
 |d(Y)|\le C\left(\frac R{|Y|}\right)^{n-2}
                 \|d\|_{L^\infty(D_R)}\quad\text{for }|Y|\ge 4R,
\]
where $C$ depends only on $n,L$.
\end{lemma}

\begin{proof}
Subtracting \eqref{heightEq} for $P_1,P_2$, we obtain
\[
 \begin{gathered}
 \divg(A\nabla d)=0\quad\text{in }D_R,\qquad
 (A\nabla d)_n=0\quad\text{on }\{t=0,\ |y|>R\},\\
 A=\int_0^1 D^2G((1-\theta)\nabla P_1+\theta\nabla P_2)\,d\theta .
 \end{gathered}
\]
By \eqref{fixedends} and
\[
 D^2G(p,q)[(\xi,\eta),(\xi,\eta)]
 =q^{-1}|\xi-q^{-1}p\eta|^2+q^{-3}\eta^2 ,
\]
we have $c(L)I\le A\le C(L)I$. The conormal condition permits
reflection across $t=0$:
\[
 d(y,-t)=d(y,t),\qquad A(y,-t)=JA(y,t)J,\qquad
 J=\operatorname{diag}(I_{n-1},-1).
\]
Thus $\divg(A\nabla d)=0$ weakly in $\{|Y|>R\}$. The first bound
follows from the maximum principle on annuli and $d(Y)\to0$.

Extend $A$ by $I$ in $B_R$. For $n\ge3$ the Green function $\Phi$
of $-\divg(A\nabla)$ in $\R^n$ with pole at zero satisfies
$c|Y|^{2-n}\le\Phi(Y)\le C|Y|^{2-n}$ by
Littman--Stampacchia--Weinberger~\cite[Sections~7 and~10, (7.9)]{LSW},
with $c,C$ depending only on $n,L$. Since $d,\Phi\to0$ at infinity
and $R^{n-2}\Phi\ge c$ on $\partial B_R$, we conclude by the maximum
principle that
\[
 |d(Y)|\le c^{-1}R^{n-2}\Phi(Y)\|d\|_{L^\infty(D_R)}
 \le \frac Cc\left(\frac R{|Y|}\right)^{n-2}\|d\|_{L^\infty(D_R)} .
\]
\end{proof}

\begin{proof}[Proof of Proposition~\ref{local}]
Suppose that $v_j$ satisfies \eqref{fixedends} and that the maps
$F_j$ in the statement satisfy
\[
 \|F_j-\mathrm{id}\|_{C^{2,\alpha}}\to0,\qquad
 v_j\ne u(\,\cdot-c,\cdot\,)\quad\text{for every }c\in\R^{n-1}.
\]
Then $v_j(0,0)>0$ for large $j$ and $\nabla_yv_j(0,0)\to0$.
By the Hessian computation in the proof of Lemma~\ref{barrier}, we have
\[
 D^2_{yy}u(0,0)=-\frac{u_{zz}(0,0)}{n-1}I_{n-1}<0 .
\]
The inverse function theorem determines a unique small $c_j\to0$ with
\begin{equation}\label{center}
 u_j(y,z)=u(y-c_j,z),\qquad \nabla_yu_j(0,0)=\nabla_yv_j(0,0).
\end{equation}
By \eqref{heightgrad} and the choice of $R$,
$P_{u_j}^\sigma(y,t)=P_u^\sigma(y-c_j,t)$ satisfies \eqref{fixedends}
for large $j$. Hence $P_{v_j}^\sigma-P_{u_j}^\sigma\to0$ at infinity
for each such $j$.

Along $\mathcal S(u)$, with $Y=(y,u(X))$, choose a smooth vector
$(B,A)$ satisfying $Q=A-B\cdot\nabla u>0$. For this we interpolate
by a partition of unity between
\[
 (0,1)\ \text{in the interior},\qquad
 (-\nabla u,0)\ \text{near }\Gamma,\qquad
 (-\sigma e_z,0)\ \text{on the ends}.
\]
Indeed $Q$ is linear in $(B,A)$ and the respective values are
$1,|\nabla u|^2,\sigma u_z>0$ on the chosen patches. We keep
$(0,1)$ near the origin, $A=0$ near $t=0$, and $(-\sigma e_z,0)$
for $|Y|\ge R$.
The map $(X,\lambda)\mapsto(X+\lambda B,u(X)+\lambda A)$
has Jacobian $Q$ at $\lambda=0$ and preserves $t$ near $\Gamma$
and $Y$ near the cut. By compactness it defines coordinates near
$K_{3R}(u)$ in which the graphs take the form
\begin{equation}\label{transverse}
 F_h(X)=X+h(X)B(X),\qquad v_h(F_h(X))=u(X)+h(X)A(X).
\end{equation}
Thus $v_j,u_j$ correspond to unique small $h_j,k_j$ with
\[
 h_j,k_j\to0\quad\text{in }C^{2,\alpha}(K_{R'}(u))
 \quad\text{for each }R'<3R .
\]
On the ends $h_j=P_u^\sigma-P_{v_j}^\sigma$ and
$k_j=P_u^\sigma-P_{u_j}^\sigma$. By Lemma~\ref{hdecay}, we have
\[
 0<M_j:=\sup_{\overline\Omega}|h_j-k_j|
 =\max_{K_R(u)}|h_j-k_j|\longrightarrow0 .
\]
For $w_j=(h_j-k_j)/M_j$ we have, uniformly in $j$,
\begin{equation}\label{normalize}
 \max_{K_R(u)}|w_j|=\sup_{\overline\Omega}|w_j|=1,\qquad
 |w_j(Y)|\le C(R/|Y|)^{n-2}\quad\text{for }|Y|\ge4R .
\end{equation}

In \eqref{transverse} the variation at fixed $X$ is $Qw$.
Since $\nabla\Delta u=0$ in $\Omega$ and $wB\cdot\nu=Qw$ on
$\Gamma$, Lemma~\ref{hessian} implies
\begin{equation}\label{linearize}
 \left.\frac{d}{d\varepsilon}\right|_{0}
 \begin{pmatrix}
 (\Delta v_{\varepsilon w})\circ F_{\varepsilon w}\\
 \frac12(1-|\nabla v_{\varepsilon w}|^2)\circ F_{\varepsilon w}
 \end{pmatrix}
 =
 \begin{pmatrix}\Delta(Qw)\\ \partial_\nu(Qw)-H Qw\end{pmatrix}.
\end{equation}
The two entries on the left depend smoothly on the derivatives of
$h=\varepsilon w$ through orders two and one, respectively, for
invertible $DF_h$. Averaging their linearizations along
$k_j+\theta(h_j-k_j)$, $0\le\theta\le1$, we obtain a homogeneous
linear problem for $w_j$. On every $K_{R'}(u)$, $R'<3R$, its
coefficients converge in $C^\alpha$ in the interior and $C^{1,\alpha}$
on the boundary to those in \eqref{linearize}. Since $Q>0$,
ellipticity and obliqueness are uniform. By \eqref{normalize} and
the Schauder estimates \cite[Sections~6.2, 6.7]{GT}, along a subsequence,
\[
 \|w_j\|_{C^{2,\alpha}(K_{2R}(u))}\le C,\qquad
 w_j\longrightarrow w\quad\text{in }C^2(K_{2R}(u)).
\]
Thus $\phi=Qw$ solves \eqref{jacobi} there. By \eqref{center},
\eqref{normalize} and $(B,A)=(0,1)$ near the origin,
\[
 \nabla_y\phi(0,0)=0,\qquad \max_{K_R(u)}|w|=1.
\]

Let $A_j$ be the matrix in Lemma~\ref{hdecay} for
$P_{v_j}^\sigma,P_{u_j}^\sigma$. By reflection, \eqref{normalize}
and the Caccioppoli inequality,
\[
 \int\eta^2|\nabla w_j|^2\,dY
 \le C\int|\nabla\eta|^2w_j^2\,dY
 \le C\int|\nabla\eta|^2\,dY
 \qquad\text{for }\eta\in C_c^\infty(\{|Y|>R\}).
\]
Passing to a further subsequence on the reflected domain, we have
$w_j\rightharpoonup w$ in $H^1_{\rm loc}$ and $w_j\to w$ in
$L^2_{\rm loc}$, with the same limit on the overlap.
On each compact $K\subset\{t\ge0,\ |Y|>R\}$, smooth convergence
of the translates and the Lipschitz bound for $D^2G$ on the range
in \eqref{fixedends} imply
\[
 \begin{aligned}
 \|\nabla P_{v_j}^\sigma-\nabla P_{u_j}^\sigma\|_{L^2(K)}
 &=M_j\|\nabla w_j\|_{L^2(K)}\to0,\\
 \|A_j-D^2G(\nabla P_u^\sigma)\|_{L^2(K)}
 &\le C\bigl(M_j\|\nabla w_j\|_{L^2(K)}
 +\|\nabla P_{u_j}^\sigma-\nabla P_u^\sigma\|_{L^2(K)}\bigr)\to0 .
 \end{aligned}
\]
For $\eta$ smooth with compact support up to $t=0$ in this region,
$A_j\nabla\eta\to D^2G(\nabla P_u^\sigma)\nabla\eta$ in $L^2$. Hence
\[
 0=\lim_{j\to\infty}\int_{D_R} A_j\nabla w_j\cdot\nabla\eta\,dY
 =\int_{D_R}D^2G(\nabla P_u^\sigma)\nabla w\cdot\nabla\eta\,dY .
\]
This includes the zero conormal condition. Local $L^2$ convergence
and boundary regularity extend \eqref{normalize} to $w$ pointwise.

Differentiating the identities preceding \eqref{heightEq} with
$\delta P=-w$, we see that $\phi=\sigma u_z w=Qw$ satisfies
\eqref{jacobi} on both ends. By Remark~\ref{weak},
$\phi\in C^\infty(\overline\Omega)$.
Since $P_u^\sigma=t+a+o(1)$ and $Q$ is bounded, \eqref{normalize} implies
$|\phi(X)|\le C(1+|X|)^{2-n}$. For a cutoff $\eta_T$ equal to one
on $B_T$, supported in $B_{2T}$, with $|\nabla\eta_T|\le C/T$,
the Robin condition and \eqref{Hmass} imply
\[
 \begin{aligned}
 \int_{\Omega\cap B_T}|\nabla\phi|^2\,dX
 &\le\int_\Omega|\nabla(\eta_T\phi)|^2\,dX\\
 &=\int_\Gamma H\eta_T^2\phi^2\,d\sigma
    +\int_\Omega|\nabla\eta_T|^2\phi^2\,dX
 \le C+CT^{-2}T^{4-2n}T^n .
 \end{aligned}
\]
Thus $\nabla\phi\in L^2(\Omega)$ and the traces decay.
By Theorem~\ref{main}(ii),
\[
 \phi=c\cdot\nabla_yu,\qquad
 0=\nabla_y\phi(0,0)=D^2_{yy}u(0,0)c
 \quad\Longrightarrow\quad c=0 .
\]
This contradicts $Q>0$ and $\max_{K_R(u)}|w|=1$.
Finally $v(y,z)=u(y-c,z)$ and $v(0,0)>0$ imply $|c|<b$.
By Proposition~\ref{LWW}(c), $\nabla_yv(0,0)=0$ implies $c=0$,
in particular under axial symmetry about the original axis.
\end{proof}

\textbf{Acknowledgments.} Yong Liu was supported by the National Key
R\&D Program of China under grant 2022YFA1005400 and by the
National Natural Science Foundation of China under grant 12471204.
Kelei Wang was supported by the National Key R\&D Program of China
under grant 2022YFA1005602 and by NSFC grants 12425108 and 12221001.
Juncheng Wei was supported by the National Key R\&D Program of China
  2022YFA1005602 and the Hong Kong General Research Fund
  ``New frontiers in singular limits of nonlinear partial differential equations.''
Wen Yang was partially supported by the National Key R\&D Program of
  China 2022YFA1006800, NSFC grant 12531010, FDCT grant 0070/2024/RIA1,
  and University of Macau research grants UMDF-TISF/2025/006/FST,
  MYRG-GRG2025-00051-FST, and MYRG-GRG2026-00034-FSC.

The authors used ChatGPT 6.2 to explore the proof. They did not
treat its output as a mathematical authority. The authors independently
verified all theorem statements and proofs and take full responsibility
for the contents of the paper.

\end{document}